\documentclass[10pt]{amsart}
\usepackage{}
\usepackage{amsfonts}
\usepackage{amsfonts,latexsym,rawfonts,amsmath,amssymb,amsthm}
\usepackage[plainpages=false]{hyperref}
\usepackage{mathrsfs}
\RequirePackage{amsmath} \RequirePackage{amssymb}
\usepackage{enumitem}
\usepackage{fancyhdr}
\usepackage{amscd,latexsym,amsthm,amsfonts,amssymb,amsmath,amsxtra}
\usepackage{amscd,mathrsfs,latexsym,amsmath,amsthm,amssymb,amsxtra,}
\usepackage{latexsym,amsmath,amsthm,amssymb,amsxtra,mathrsfs}
\usepackage[all]{xy}
\usepackage{longtable}
\usepackage{verbatim}
\usepackage{bm}
\usepackage{mathtools}
\usepackage{color}
\usepackage{booktabs}
\usepackage{tabularx}
\usepackage[font=small,labelfont=small]{caption}



\numberwithin{equation}{section}

\renewcommand{\theequation}{\arabic{section}.\arabic{equation}}

\newcommand{\al}{\alpha}

\newcommand{\la}{\lambda}
\newcommand{\La}{\Lambda}

\def\ga{\gamma}

\newcommand{\beq}{\begin{equation}}
\newcommand{\eeq}{\end{equation}}
\newcommand{\beqs}{\begin{eqnarray*}}
\newcommand{\eeqs}{\end{eqnarray*}}
\newcommand{\beqn}{\begin{eqnarray}}
\newcommand{\eeqn}{\end{eqnarray}}
\newcommand{\beqa}{\begin{array}}
\newcommand{\eeqa}{\end{array}}

\def\pa{\partial}
\def\var{\varepsilon}
\def\lra{\longrightarrow}
\def\La{\Lambda}
\def\la{\lambda}

\def\na{\nabla}

\def\p{\prime}

\def\bc{\begin{center}}
\def\ec{\end{center}}

\def\p{\partial}

\def\pr{\prime}

\def\begeq{\begin{equation}}
\def\endeq{\end{equation}}
\def\and{\quad{\rm and}\quad}

\def\Del{\Delta}

\let\lra=\longrightarrow

\def\mapright\#1{\,\smash{\mathop{\lra}\limits^{\#1}}\,}

\def\Sph{\mathbb{S}}

\def\Ric{\mathrm{Ric}}

\newtheorem{prop}{Proposition}[section]
\newtheorem{theo}[prop]{Theorem}
\newtheorem{lem}[prop]{Lemma}

\newtheorem{cor}[prop]{Corollary}
\newtheorem{rem}[prop]{Remark}

\newtheorem{conj}[prop]{Conjecture}

\begin{document}
\bibliographystyle{plain}

\title  {Rigidity of cohomogeneity one shrinking gradient Ricci solitons on \texorpdfstring{$\Sph^4$}{} and \texorpdfstring{$\Sph^2\times \Sph^2$}{}}

\date{}

\author {Yuxing $\text{DENG}^*$ }
\author { Guohao $\text{WANG}$ }

    \thanks {* Supported by National Key R$\&$D Program of China 2022YFA1007600 and NSFC No. 12571059.}

\address{ Yuxing Deng\\School of Mathematics and Statistics, Beijing Institute of Technology,
Beijing, 100081, China\\
6120180026@bit.edu.cn}

\address{ Guohao Wang\\School of Mathematics and Statistics, Beijing Institute of Technology,
Beijing, 100081, China\\
3120245981@bit.edu.cn}

\begin{abstract}
    We prove that a cohomogeneity one shrinking gradient Ricci soliton on $\Sph^4$ or $\Sph^2\times \Sph^2$ must be the round metric or the product of round metrics up to scaling. The rigidity theorem solves a conjecture of Buttsworth~\cite{Buttsworth2022}.
\end{abstract}

\maketitle


\section{introduction}

 A shrinking gradient Ricci soliton is a triple \((M,g,f)\) satisfying
\begin{align}\label{eq:intro-soliton}
    \operatorname{Ric}+\nabla^2f=\lambda g,
\qquad \lambda>0.
\end{align}
where $g$ is a metric, $f$ is a smooth function and $\lambda$ is a positive constant. It generates a self-similar solution of the Ricci flow. 
These metrics evolve under Ricci flow by diffeomorphisms and scaling. Bamler showed that the tangent flow at infinity of a singularity model is a metric soliton, which can be regarded as the shrinking soliton on a singular space\cite{Bamler}. The classification of shrinking Ricci solitons therefore gives the possible asymptotic geometries of singularities. Since the shrinking gradient Ricci solitons may arise as blow-up limits at Type-I singularities\cite{Naber2010,EndersMuellerTopping2011}, the classification of shrinking Ricci solitons is a central problem in the study of the Ricci flow singularities. 

In dimension three, the work of Perelman\cite{Perelman2003}, Ni–Wallach\cite{NiWallach2008}, and Cao–Chen–Zhu\cite{CaoChenZhu2009} leads to a complete classification: up to scaling, a complete shrinking gradient Ricci soliton is the Gaussian soliton on \(\mathbb R^3\), a quotient of the round sphere, or a quotient of the round cylinder. 

In dimension four, shrinking gradient Ricci solitons are classified under nonnegative curvature condition. Naber \cite{Naber2010} classified noncompact shrinkers with bounded nonnegative curvature operator as finite quotients of \(\mathbb R^4\), \(\Sph^2\times\mathbb R^2\), or \(\Sph^3\times\mathbb R\). Munteanu and Wang generalized this result to higher dimensions\cite{MW}.  Li, Ni, and Wang \cite{LiNiWang2018} showed that a complete four-dimensional shrinker with positive isotropic curvature is a quotient of \(\Sph^4\) or \(\Sph^3\times\mathbb R\). Cao, Ribeiro, and Zhou \cite{CaoRibeiroZhou2021} obtained further rigidity under pointwise conditions involving the self-dual or anti-self-dual Weyl tensor. Recently, Dung, Ribeiro Jr and Tran proved that complete noncompact shrinking gradient Ricci solitons with cohomogeneity one $U(2)$-action must be isometric to FIK shrinker \cite{DRT}.

In complex dimension two, shrinking gradient Kähler-Ricci solitons are completely classified. In the compact case, the underlying complex manifold must be a del Pezzo surface~\cite{LiWang2025}. Each such surface admits a K\"ahler-Einstein metric~\cite{Tian1990} except for the blow-ups of $\mathbb {CP}^2$ at one or two points, on which nontrivial shrinking K\"ahler Ricci solitons were constructed by Koiso and Cao~\cite{Koiso1990,Cao1996} and Wang--Zhu~\cite{WangZhu2004} respectively. Moreover, the shrinking K\"ahler-Ricci soliton metric on each del Pezzo surface is unique up to scaling and holomorphic automorphisms~\cite{TianZhu2000,TianZhu2002}. In the noncompact case, based on the work \cite{MunteanuWang2019,ConlonDeruelleSun2024,CifarelliConlonDeruelle2024}, Bamler, Cifarelli, Conlon, and Deruelle~\cite{BCCD2024} classified shrinking K\"ahler-Ricci solitons with   bounded curvature. They showed that such  a K\"alher Ricci shrinking  soliton on  the complex surface is the Guassian soliton on $\mathbb C^2$, the FIK shrinker on the blow-up of $\mathbb C^2$, the standard product soliton on $\mathbb{CP}^1\times \mathbb C$ or the BCCD soliton on the blow-up of $\mathbb{CP}^1\times \mathbb C$  constructed by Bamler-Cifarelli-Conlon-Deruelle~\cite{BCCD2024}. Li and Wang~\cite{LiWang2025} subsequently removed the bounded curvature assumption and completed the classification.

  However, the classification of four-dimensional compact shrinking Ricci solitons remains open.  This motivates the study of rigidity without prescribing the sign of the curvature. Cohomogeneity one symmetry provides a natural setting for this problem.
  
The picture of compact shrinking graidient Ricci solitons of cohomogeneity one action is rich. Besides the round sphere, the Fubini–Study metric, and the round product on \(\Sph^2\times \Sph^2\), compact examples include Page’s Einstein metric \cite{Page1978} and the non-Einstein Koiso–Cao Kähler shrinker \cite{Koiso1990,Cao1996}. Thus in the compact setting, shrinking solitons need not be Einstein. In the Einstein metric setting, Böhm constructed cohomogeneity one Einstein metrics on higher dimensional spheres that are not isometric to round metrics \cite{Bohm1998}. In particular, it shows that cohomogeneity one symmetry on shrinking gradient Ricci solitons on spheres need not force roundness.

On the other hand, in dimension 4, Broder~\cite{Broder2026} recently classified cohomogeneity one Einstein metrics on closed four-manifolds, proving in particular that such an Einstein metric on \(\Sph^4\) is round and an Einstein metric on $\Sph^2\times \Sph^2$ is the product of round metrics. As Einstein metrics are special cases of Ricci solitons, an interesting question is whether we can show roundness of cohomogeneity one shrinking gradient Ricci solitons on $\Sph^4$ and $\Sph^2 \times \Sph^2$. A particularly natural cohomogeneity one action on $\Sph^4$ is the standard \(\mathrm{SO}(2)\times\mathrm{SO}(3)\) action induced by the splitting \(\mathbb R^5=\mathbb R^2\oplus\mathbb R^3\). Its invariant metrics take the doubly warped form
\[
g=ds^2+a(s)^2\,d\theta^2+b(s)^2\,g_{\Sph^2}.
\]
Buttsworth \cite{Buttsworth2022} proved uniform upper bounds for the curvature and volume, together with a uniform positive lower bound for the injectivity radius, for shrinking solitons with this symmetry and normalization \(\lambda=1\). These estimates establish compactness of the normalized family and led to the following conjecture.

\begin{conj}[{\cite[Conjecture~1]{Buttsworth2022}}]\label{conj}
    Every shrinking gradient Ricci soliton on \(\Sph^4\) invariant under the standard \(\mathrm{SO}(2)\times\mathrm{SO}(3)\) action is round, up to scaling and diffeomorphism.
\end{conj}

In this paper, we prove the uniqueness of cohomogeneity one shrinking gradient Ricci solitons on \(\Sph^4\), which resolves Conjecture \ref{conj} as a specal case.

\begin{theo}\label{thm:main-s4}
    Let \((\Sph^4,g,f)\) be a shrinking gradient Ricci soliton whose metric admits an effective isometric action of a compact Lie group with cohomogeneity one. Then  \((\Sph^4,g)\) is isometric to the round sphere of constant sectional curvature $1$ up to scaling.
\end{theo}

Moreover, we also prove the rigidity of  cohomogeneity one shrinking gradient Ricci solitons on $\Sph^2\times \Sph^2$.

\begin{theo}\label{thm:main-s2s2}
    Let $(\Sph^2\times \Sph^2,g,f)$ be a shrinking gradient Ricci soliton whose metric admits an effective isometric action of a compact Lie group with cohomogeneity one. Then $(\Sph^2\times\ \Sph^2,g)$ must be the product of round metrics of constant sectional curvature 1 up to scaling.
\end{theo}

These two theorems require no additional curvature assumption and our result extends the rigidity result of Broder~\cite{Broder2026} to shrinking gradient Ricci solitons by controlling the additional terms contributed by the potential. In particular, it shows that no non-Einstein cohomogeneity one shrinking gradient Ricci solitons exist on $\Sph^4$. This is consistent with a folklore conjecture that every compact four-dimensional gradient shrinking Ricci soliton is Einstein or Kähler~(see~\cite{CaoRibeiroTran2026}).

The proof of $\Sph^4$ and $\Sph^2\times \Sph^2$ both involve three actions. Using the earlier classification results of compact four dimensional cohomogeneity one manifolds, we can reduce to consider the product \(\mathrm{SO}(2)\times\mathrm{SO}(3)\) action, the suspension \(\mathrm{SU}(2)\) action, and the irreducible \(\mathrm{SO}(3)\) action. The latter two cases lead to three-function metrics
\[
g=ds^2+a_1(s)^2\omega_1^2
       +a_2(s)^2\omega_2^2
       +a_3(s)^2\omega_3^2.
\]
The difference between $\Sph^4$ and $\Sph^2\times \Sph^2$ is that they may have different singular orbits under the above three actions and hence subject to different smooth-closing conditions at the endpoints. The main issue is to exclude non-Einstein solutions that extend smoothly across both ends of the orbit interval.

Our principal analytic tool is a scalar equation for the derivative of the potential. Let \(h=f'\) and \(L_s\) be the shape operator and \(\mathcal H=\operatorname{tr}L_s\) be the mean curvature of a principal orbit. In both cases of $\Sph^4$ and $\Sph^2\times\Sph^2$, we obtain
\[
\mathcal Lh=0,
\]
where $\mathcal Lu:=u''+(\mathcal H-h)u'+(1-|L_s|^2)u$. The spectral gap for the drifted Laplacian \cite{ChengZhou2017} implies that \(h\) either vanishes identically or has a strict sign on the regular interval. We establish a comparison principle that if there exists  some positive comparison function \(P\) for which \(\mathcal LP/P\) has a favorable sign, then a weighted integration-by-parts identity, together with the smooth-closing conditions, forces \(h\equiv0\). Hence, such a shrinking soliton must be Einstein. This allows us to use the classification result of cohomogeneity one Einstein manifolds by Broder~\cite{Broder2026} to get our desired rigidity results. 

The paper is organized as follows. Section 2 recalls the cohomogeneity one soliton equations and the reduction of the possible actions on \(\Sph^4\) and $\Sph^2\times \Sph^2$. Section 3 establishes the sign property for \(f'\), the weighted vanishing criterion, and a regular-singular uniqueness lemma. Section 4 treats the classification of cohomogeneity one shrinking gradient Ricci solitons on $\Sph^4$ and Section 5 gives the classification on $\Sph^2\times \Sph^2$. Appendix A contains the endpoint expansions used in the \(\mathrm{SO}(3)\) analysis.

\medskip
\noindent\textbf{Declaration of AI use.} ChatGPT provided the comparison principle in Lemma~\ref{lem:comparison zero} and the choice of $P$ in Proposition \ref{prop:h=0 sum}. The authors extended this approach to establish the classification of cohomogeneity one shrinking gradient Ricci solitons on both $\Sph^4$ and $\Sph^2\times \Sph^2$. All proofs presented in the final manuscript were written and verified by the authors themselves and no AI-generated proof text is included. The authors take full responsibility for the correctness of the mathematical content of this paper.

\section{Preliminaries about cohomogeneity one actions }
\label{sec:preliminaries}

In this section we collect some preliminaries of cohomogeneity one actions on $\Sph^4$ and $\Sph^2\times \Sph^2$ that will be used in the proof of Theorem~\ref{thm:main-s4} and Theorem \ref{thm:main-s2s2}. First, following  \cite{DancerWang2011}, we recall the group diagram description of a cohomogeneity one action and the reduction of the soliton
equation to an ordinary differential equation on the orbit space.  Then we
record some identities for a shrinking gradient Ricci soliton that will be
used repeatedly below.  We finish by recalling the classification of all
possible cohomogeneity one actions on $\mathbb S^4$ and $\Sph^2\times \Sph^2$.

Let $G$ be a compact Lie group acting smoothly on a connected manifold $M$.
The action has \emph{cohomogeneity one} if the orbit space $M/G$ is
one-dimensional. By Mostert's classification~\cite{Mostert}, the orbit space $M/G$ for a cohomogeneity one action has the following four types:
\begin{align*}
    &(1)\,M/G \cong \mathbb R;\qquad (2)\, M/G \cong [0,+\infty) ;\\
    &(3)\, M/G\cong \mathbb S^1;\qquad(4)\, M/G \cong [0,1].
\end{align*}
Cases $(1),(2)$ give us noncompact manifold $M$. For case $(3)$, $M$ is a total space of a fiber bundle over $\Sph^1$, which is not simply connected. Hence, if we consider a cohomogeneity one action on $\mathbb S^4$ or $\Sph^2 \times \Sph^2$, then the orbit space must be diffeomorphic to a closed interval, i.e., the case $(4)$.

If the orbit space is a closed interval, then there are two non-principal orbits. Let $H$ be the isotropy group of principal orbits and $K_{\pm}$ be isotropy groups of two non-principal orbits. Then
\[
    H\subset K_{-},K_{+}\subset G
\]
is called the \emph{group diagram} of the action.  The slice theorem gives
\[
    K_{\pm}/H\cong \mathbb S^{\ell_{\pm}},
\]
where $\ell_{\pm}+1$ is the codimension of the corresponding singular orbit. Using this, we can reconstruct $M$ as
\begin{equation}
    M\cong G\times_{K_{-}}D^{\ell_{-}+1}
       \mathop{\cup}_{G/H}
       G\times_{K_{+}}D^{\ell_{+}+1}.
    \label{eq:group-diagram-decomposition}
\end{equation}
Conversely, a group diagram with the indicated spherical quotient conditions
determines a cohomogeneity one manifold by the construction
\eqref{eq:group-diagram-decomposition}.

For an invariant Riemannian metric under a cohomogeneity one action, let $s$ be an arclength coordinate on the regular part of the orbit space.  Away from the singular orbits the metric
can then be written as
\begin{equation}\label{eq:cohom-one-metric}
    g=ds^2+g_s,
    \qquad 0<s<T,
\end{equation}
where $g_s$ is a smooth one-parameter family of $G$-invariant metrics on the
principal orbit $G/H$ and $s=0,T$ denote two singular orbits. Let $L_s$ be the shape operator of the orbit $\lbrace s \rbrace\times G/H$, i.e., for any $X\in T(\lbrace s \rbrace \times  G/H)$,
\begin{align}\label{eq:def-Ls-first}
    L_s(X):=\na _X\p_s,
\end{align}
where $\pa_s$ is a unit $G$-equivariant normal vector field along principal orbits with $\na_{\pa_s}\pa_s=0$ and we identify a tangential vector $X$(i.e., an element in the Lie algebra of $G$ quotient by the Lie algebra of $H$) with a vector field on $M$ by action field method:
\begin{align}\label{eq:action-field}
    X(p):=\frac{d}{dt}\Big|_{t=0}\exp(tX)p,\qquad \forall\, p\in M.
\end{align}
By a direct computation, we have~(cf.~\cite{DancerWang2011})
\begin{align}\label{eq:Ls-gs}
    \dot g_s(X,Y)=2g_s(L_s(X),Y))
\end{align}
for any two tangential vector fields $X,Y$, where dot means differentiation with respect to $s$. Hence,
\begin{equation}\label{eq:shape-operator-convention}
    L_s=\frac12 g_s^{-1}\dot g_s.
\end{equation}  
By our convention of identifying a tangential vector field by action field method \eqref{eq:action-field}, $[\pa_s,X]=0$ for any tangential vector $X$. Then we have the
following connection identities:
\begin{equation}\label{eq:connection-formulas-cohom-one}
\begin{aligned}
    \nabla_{\pa_s}\pa_s&=0,\\
    \nabla_{\pa_s}X=\nabla_X\pa_s&=L_sX,\\
    \nabla_XY&=\nabla^{s}_XY-\langle L_sX,Y\rangle \pa_s,
\end{aligned}
\end{equation}
for vector fields $X,Y$ tangent to a principal orbit, where $\nabla^s$ is the
Levi--Civita connection of $(G/H,g_s)$.  In particular,
$\langle\nabla_X\pa_s,Y\rangle=\langle L_sX,Y\rangle$ and
$\langle\nabla_XY,\pa_s\rangle=-\langle L_sX,Y\rangle$.

If the metric
extends smoothly across both singular orbits, smoothness imposes representation-dependent parity and compatibility conditions, to be specified in each action type.  In particular, a
smooth $G$-invariant function $u$ on $M$ is a function of $s$ on the regular set
and satisfies
\begin{equation}\label{eq:invariant-function-endpoints}
    u'(0)=u'(T)=0.
\end{equation}
Moreover, the Hessian of such a radial function $u=u(s)$ with respect to
\eqref{eq:cohom-one-metric} is
\begin{equation}
    \nabla^2u=u''\,ds^2+u' L_s,
    \label{eq:radial-hessian}
\end{equation}
where the second term is viewed as a symmetric two-tensor on the principal
orbit. 

The following lemma tells us that we can always assume that the potential function $f$ is $G$-invariant.

\begin{lem}
\label{lem:invariant-potential}
    Let $(M,g,f)$ be a shrinking gradient Ricci soliton satisfying \eqref{eq:intro-soliton}. Suppose that a compact Lie group $G$ acts isometrically on $(M,g)$. Then there is a $G$-invariant potential satisfying the same soliton equation.
\end{lem}

\begin{proof}
    The proof of \cite[Theorem~2.1]{Deng2026} can be applied verbatim if we replace the steady soliton equation $\Ric+\na^2 f=0$ with the shrinking soliton equation \eqref{eq:intro-soliton}.
\end{proof}

Consequently, if $(M,g,f)$ is a $G$-invariant shrinking gradient Ricci soliton, we always assume that $f$ is $G$-invariant.
By \eqref{eq:radial-hessian}, the soliton equation \eqref{eq:intro-soliton} splits into its normal and tangential components as
\begin{align}
    &\operatorname{Ric}(\partial_s,\partial_s)+f''=\lambda, \label{eq:orbital-soliton-eq} \\
    &\operatorname{Ric}\big|_{T(G/H)}+f'L_s=\lambda g_s.\label{eq:tangential-soliton-eq}
\end{align}
Thus the shrinking soliton equation \eqref{eq:intro-soliton} turns into an ODE system with possible boundary conditions. 

Next, we recall some basic identities for shrinking gradient Ricci solitons. Throughout the paper, a shrinking gradient Ricci soliton is a triple $(M^n,g,f)$ satisfying
\begin{equation}
    \operatorname{Ric}+\nabla^2f=\lambda g,
    \qquad \lambda>0.
    \label{eq:shrinker-equation-section-two}
\end{equation}
Tracing the soliton equation gives
\begin{equation}\label{eq:shrinker-trace-identity}
    R+\Delta f=n\lambda.
\end{equation}

We also have the following identities.

\begin{lem}
\label{lem:shrinker-identities}
    Let $(M^n,g,f)$ be a shrinking gradient Ricci soliton satisfying \eqref{eq:shrinker-equation-section-two}. Then
    \begin{align}
        \nabla R&=2\operatorname{Ric}(\nabla f,\cdot),
        \label{eq:gradient-scalar-identity}\\
        \Delta_fR&=2\lambda R-2|\operatorname{Ric}|^2,
        \label{eq:weighted-scalar-identity}\\
        R+&|\nabla f|^2-2\lambda f=C,
        \label{eq:hamilton-identity-shrinker}
    \end{align}
    where $\Delta_f:=\Delta-\langle\nabla f,\nabla\,\cdot\,\rangle$ and $C$ is a constant.
\end{lem}

\begin{proof}
    Taking the divergence of \eqref{eq:shrinker-equation-section-two} and
    using \eqref{eq:shrinker-trace-identity} yields
    \[
        \frac12\nabla R+\nabla\Delta f
        +\operatorname{Ric}(\nabla f,\cdot)=0,
        \qquad \nabla\Delta f=-\nabla R,
    \]
    which is \eqref{eq:gradient-scalar-identity}.  Differentiating this
    identity, using the soliton equation to replace $\nabla^2f$, and commuting
    covariant derivatives gives
    \eqref{eq:weighted-scalar-identity}.  Finally,
    \[
    \begin{aligned}
        \nabla\bigl(R+|\nabla f|^2-2\lambda f\bigr)
        &=2\operatorname{Ric}(\nabla f,\cdot)
          +2\nabla^2f(\nabla f,\cdot)-2\lambda\,df=0,
    \end{aligned}
    \]
    proving \eqref{eq:hamilton-identity-shrinker}.
\end{proof}

Now we classify all possible cohomogeneity one actions on $\Sph^4$ and $\Sph^2 \times \Sph^2$. Indeed, the classification of smooth compact four-manifolds with cohomogeneity one actions was developed by Parker. Straume and Hoelscher
\cite{Parker1986,Straume1996,Hoelscher2010} refined and organized the corresponding low cohomogeneity group diagrams. Restricting their list to the
underlying manifold $\mathbb S^4$ and $\Sph^2 \times \Sph^2$ we can get the following cases.

\begin{prop}\label{prop:action-s4}
    Let \(M\) be diffeomorphic to \(\Sph^4\) or \(\Sph^2\times \Sph^2\) and \(G\) be a compact Lie group acting smoothly on \(M\) with cohomogeneity one. Then the identity component \(G^0\) also acts with cohomogeneity one and \(M/G^0\) is a closed interval with two singular endpoint orbits.

Moreover, there exists a connected closed subgroup \(G_1\subseteq G^0\) having the same orbits as \(G^0\) such that, after quotienting by its ineffective kernel, the induced action is equivariantly diffeomorphic to one of the actions in Table \ref{tab-cohomogeneity-prop}, up to interchange of the singular orbits.

\begin{table}[htbp]
     \centering
    \renewcommand{\arraystretch}{1.15}
    \resizebox{\textwidth}{!}{
        \begin{tabular}{lllll}
        \toprule
        \textit{M} & \textit{Acting group} & \textit{Action} & \textit{Principal orbit} & \textit{Singular orbits} \\
        \midrule
        \(\Sph^4\) & \(\mathrm{SU}(2)\) & Suspension & \(\Sph^3\) & \((\{\mathrm{pt}\}, \{\mathrm{pt}\})\) \\
        
        \(\Sph^4\) & \(\mathrm{SO}(2) \times \mathrm{SO}(3)\) & Sum action & \(\Sph^1 \times \Sph^2\) & \((\Sph^1, \Sph^2)\) \\
        
        \(\Sph^4\) & \(\mathrm{SO}(3)\) & Conjugation & \(\mathrm{SO}(3)/(\mathbb Z_2\times \mathbb Z_2)\) & \((\mathbb{RP}^2, \mathbb{RP}^2)\) \\
        
        \(\Sph^2 \times \Sph^2\) & \(\mathrm{SO}(2) \times \mathrm{SO}(3)\) & Product action & \(\Sph^1 \times \Sph^2\) & \((\Sph^2, \Sph^2)\) \\
        
        \(\Sph^2 \times \Sph^2\) & \(\mathrm{SO}(3)\) & Lens-space family (\(m \ge 1\)) & \(\mathrm{SO}(3)/\mathbb Z_m\) & \((\Sph^2, \Sph^2)\) \\
        \bottomrule
    \end{tabular}
    }
    \caption{Cohomogeneity one actions on $\Sph^4$ and $\Sph^2\times \Sph^2$} 
    \label{tab-cohomogeneity-prop} 
\end{table}

The suspension, sum, and conjugation actions are the standard actions on
\begin{align*}
    S(\mathbb H\oplus\mathbb R),\qquad
S(\mathbb R^2\oplus\mathbb R^3),\qquad
S\bigl(\operatorname{Sym}_0^2(\mathbb R^3)\bigr)
\end{align*}
respectively, where $S(V)$ means the unit sphere centered at origin of the vector space $V$ with respect to some fixed metric. The product action consists of circle rotations on the first \(\Sph^2\) factor and the standard \(\mathrm{SO}(3)\) action on the second.

Consequently, every \(G\)-invariant Riemannian metric on \(M\) is invariant under one of these reduced actions.
\end{prop}

\begin{proof}
    Since $\dim G=\dim G^0$, restriction to \(G^0\) preserves orbit dimensions. By the discussion above, a real line orbit or a half line orbit space yields a noncompact manifold and a circle orbit space gives us a non-simply-connected manifold. Hence, the orbit space of a cohomogeneity one action on $M$ must be a closed interval. The remaining assertions follow from the classification of reduced connected cohomogeneity one actions on simply connected four-manifolds~(see Parker, Hoelscher, and Donovan~\cite[\textsection2, Table~2]{Donovan2025}).
\end{proof}

\begin{rem}\label{rem:different-configuration}
For the last row of Table 1, we lift the $\operatorname{SO}(3)$-action
to an $\operatorname{SU}(2)$-action with principal orbit
$\operatorname{SU}(2)/\mathbb{Z}_{2m}$.
By \cite[Theorem 3.1]{Donovan2025}, the soliton metric
takes the form \eqref{eq:su2-bianchi-metric}.
According to \cite[Remark 3.5 and Table 4]{Donovan2025},
up to relabeling, the collapsing coefficients satisfy
\[
    a_1(0)=a_1(T)=0
    \qquad\text{or}\qquad
    a_1(0)=a_2(T)=0,
\]
where the latter case is possible only when $m=1$.
We will treat these two cases in Sections 5.2 and 5.3 respectively.
\end{rem}

\section{The potential equation and comparison lemmas}
\label{sec:critical-lemmas}

In this section we isolate some one-dimensional facts that will be used
repeatedly in the classification argument.  First, we derive a linear equation satisfied by the derivative of the soliton potential, from which we can get a linear differential operator $\mathscr L$. Next, we show a dichotomy of the sign of the first derivative of the potential function. Finally, we prove a regular-singular uniqueness result, which gives us a precise expansion of warping functions in the next section.

Throughout this section, $M$ is diffeomorphic to $\Sph^4$ or $\Sph^2\times \Sph^2$ and $(M,g,f)$ is a cohomogeneity one shrinking gradient Ricci soliton with $g$ of the form \eqref{eq:cohom-one-metric} and $f=f(s)$ on the regular part. Let
\begin{align}\label{eq:def-H-Ls}
     \mathcal H=\operatorname{tr}L_s,
    \qquad |L_s|^2=\operatorname{tr}(L_s^2),
\end{align}
where $L_s$ is the shape operator defined in \eqref{eq:def-Ls-first}.  Let  
\begin{align}\label{eq:def-h}
    h=f^{\pr}.
\end{align}
  All derivatives below are with respect to $s$. The smoothness conditions \eqref{eq:invariant-function-endpoints} imply that
  \begin{align}\label{eq:h-boundary}
      h(0)=h(T)=0
  \end{align}
  
  First, we show that $ \mathscr L(h)=0$, where the second-order operator $\mathscr L$ is defined by
\begin{equation}\label{eq:operator-L}
    \mathscr L v
      :=v''+(\mathcal H-f')v'+(\lambda-|L_s|^2)v.
\end{equation}
  
\begin{prop}\label{prop:eq-h}
    Let $h,\,\mathcal{H},\, |L_s|^2$ be defined as in \eqref{eq:def-H-Ls} and \eqref{eq:def-h}. Then
    \begin{equation}\label{eq:critical-fprime}
    \mathscr L(h)=h''+(\mathcal H-h)h'+(\lambda-|L_s|^2)h=0.
\end{equation}
\end{prop}

\begin{proof}
By the commutation formula, the shrinking soliton equation \eqref{eq:intro-soliton}, its trace identity \eqref{eq:shrinker-trace-identity}, and \eqref{eq:gradient-scalar-identity},
\begin{equation}\label{eq:weighted-gradient-eigenfield}
    \begin{aligned}
        \Delta_f\nabla f
    &=\nabla\Delta f+\operatorname{Ric}(\nabla f,\cdot)^{\sharp}
      -\nabla_{\nabla f}\nabla f \\
    &=-\nabla R+2\operatorname{Ric}(\nabla f,\cdot)^{\sharp}
      -\lambda\nabla f=-\lambda\nabla f.
    \end{aligned}
\end{equation}
Let $\{e_i\}_{i=1}^{3}$ be an orthonormal
frame tangent to a principal orbit which diagonalizes $L_s$, say $L_se_i=\ell_i e_i$.  From \eqref{eq:connection-formulas-cohom-one},
\[
    \nabla_{\pa_s}(h\pa_s)=h'\pa_s,
    \qquad
    \nabla_{e_i}(h\pa_s)=h\ell_i e_i,
    \qquad
    \langle\nabla_{e_i}e_i,\pa_s\rangle=-\ell_i.
\]
Consequently,
\[
\begin{aligned}
 \left\langle\nabla^2(h\pa_s)(\pa_s,\pa_s),\pa_s\right\rangle&=h'',\\
 \left\langle\nabla^2(h\pa_s)(e_i,e_i),\pa_s\right\rangle
 &=\ell_i h'-\ell_i^2h.
\end{aligned}
\]
Tracing over $\pa_s,e_1,\ldots,e_{3}$ gives
\begin{equation}
    \left\langle\Delta(h\pa_s),\pa_s\right\rangle
       =h''+\mathcal H h'-|L_s|^2h.
    \label{eq:rough-laplacian-radial-vector}
\end{equation}
Since $\nabla f=h\pa_s$, the drift term is
\begin{equation}
    \left\langle\nabla_{\nabla f}(h\pa_s),\pa_s\right\rangle=hh'.
    \label{eq:drift-radial-vector}
\end{equation}
Taking the $\pa_s$-component of \eqref{eq:weighted-gradient-eigenfield} therefore
produces equation \eqref{eq:critical-fprime}.
\end{proof}

The following corollary converts the equation \eqref{eq:critical-fprime} into a divergence form.

\begin{cor}\label{cor:h-divergence}
    Let $h,\,\mathcal{H},\,|L_s|^2$ be defined as in \eqref{eq:def-h} and \eqref{eq:def-H-Ls}. Let
    \begin{align}\label{eq:def-Vmu}
        V(s)=\mathrm{Vol}_g(\text{principal orbit at}~s),\qquad \mu(s)=V(s)e^{-f(s)}.
    \end{align}
    Then
    \begin{align}\label{eq:h-divegence form}
        -(\mu h^{\pr})^{\pr}+|L_s|^2\mu h=\la \mu h. 
    \end{align}
\end{cor}

\begin{proof}
    By the paragraph between equations (3.1) and (3.2) in \cite{DancerHallWang2013},
    \begin{align*}
        \frac{V^\pr}{V}=\operatorname{tr}L_s=\mathcal H.
    \end{align*}
    Then
    \begin{align}\label{eq:mu prime}
        \frac{\mu^\pr}{\mu}=\mathcal H-f^{\pr}
    \end{align}
    By \eqref{eq:critical-fprime} and a direct computation we have
    \begin{align*}
        -(\mu h^{\pr})^\pr+|L_s|^2 \mu h
        =\mu(-h^{\pr\pr}+(f^{\pr}-\mathcal H)h^{\pr}+|L_s|^2 h)
        =\la\mu h.
    \end{align*}
\end{proof}

With the help of the divergence form \eqref{eq:h-divegence form} satisfied by $h$, we can give a criterion for determining $h\equiv 0$.

\begin{lem}\label{lem:comparison zero}
    Suppose $P$ is a smooth function on $(0,T)$ satisfying
    \begin{align}\label{eq:LP}
        \mathscr L P=\Theta P,
    \end{align}
    where $\mathscr L$ is the operator defined in \eqref{eq:operator-L}. And $P>0$ on $(0,T)$. Let 
    \begin{align*}
        z=\frac{h}{P}.
    \end{align*}
    If $z$ can be extended to a smooth function on $[0,T]$ and
    \begin{align*}
        \lim_{s\to 0^+}(\mu P^2)(s)=\lim_{s\to T^-}(\mu P^2)(s)=0,
    \end{align*}
    where $\mu$ is the function defined in \eqref{eq:def-Vmu},
    then
    \begin{align}\label{eq:int z}
        \int_0^T \big( (z^\pr)^2-\Theta z^2 \big)\mu P^2ds=0.
    \end{align}
    In particular, if $\Theta<0$ on $(0,T)$, then $h\equiv0$.
\end{lem}

\begin{proof}
    By the definition of the operator $\mathscr L$ in \eqref{eq:operator-L} and the equations \eqref{eq:critical-fprime}, \eqref{eq:LP} satisfied by $h,P$, we can compute that
    \begin{align*}
        0=\mathscr L(h)=\mathscr L(Pz)=Pz^{\pr\pr}+(2P^\pr+(\mathcal H-h)P)z^{\pr}+\Theta Pz.
    \end{align*}
    Combining this with \eqref{eq:mu prime} shows that
    \begin{align*}
        (\mu P^2z^\pr)^\pr+\Theta \mu P^2z=0.
    \end{align*}
    Multiplying by $z$ and integrating by parts give us \eqref{eq:int z}.
\end{proof}

 Next lemma tells us that the potential function $f$ is either constant or $f^{\pr}$ does not change sign.

\begin{lem}\label{lem:u-change sign}
    Let $h$ be defined as in \eqref{eq:def-h}. Then either $h\equiv0$, or $h$ has one strict sign on the principal part $s\in (0,T)$, i.e., $h>0$ on $(0,T)$ or $h<0$ on $(0,T)$.
\end{lem}

\begin{proof}
    Let $\La_1$ be the first positive eigenvalue of $-\Del_f$. Then by \cite[Corollary 1]{ChengZhou2017},
    \begin{align*}
        \La_1>\lambda,
    \end{align*}
    where $\la$ is the constant in the shrinking gradient soliton equation \eqref{eq:intro-soliton}. Combining this with the variational characterization of the first eigenvalue of $-\Del_f$~(cf.~\cite[Section~2]{ChengZhou2017}), we get that
    \begin{align}\label{eq:poincare}
        \int _M |\na u|^2 e^{-f}dV_g> \lambda \int_M u^2 e^{-f}dV_g
    \end{align}
    for any $u$ satisfies
    \begin{align*}
        u\in W^{1,2}(M,e^{-f}dV_g),\,u\not\equiv 0, \,\int_Mue^{-f}dV_g=0.
    \end{align*}
    Let
    \begin{align*}
        h_+=\max \lbrace h, 0\rbrace ,\qquad h_-=\max \lbrace -h,0 \rbrace.
    \end{align*}
    Suppose that $h\not\equiv0$ but $h$ changes its sign on $(0,T)$, then $h_+,h_-\not\equiv 0$. Let
    \begin{align*}
        I_+=\int_0^T h_+(s) \mu(s)ds,\qquad I_-=\int_0^T h_-(s)\mu(s) ds,
    \end{align*}
    where $\mu(s)$ is the function defined in \eqref{eq:def-Vmu}. By our assumption, $I_+,I_-$ are strictly positive. Then we can define
    \begin{align*}
        c=\frac{I_+}{I_-}>0.
    \end{align*}
    The function $w:=h_+-ch_-$ satisfies
    \begin{align*}
        \int_Mwe^{-f}dV_g=\int_0^Tw(s)e^{-f(s)}V(s)ds=  \int_0^T w(s)\mu(s) ds=I_+-cI_-=0.
    \end{align*}
    Moreover, since $w=h_+$ on $\lbrace h>0 \rbrace$, we have that $w\not\equiv 0$. Since $h$ is a smooth function on $(0,T)$ and near a singular orbit of codimension $m+1$,
    \begin{align*}
        \mu(s)=cs^m(1+O(s^2)),\quad h(s)=O(s),\quad h^{\pr}(s)=O(1),\quad |L_s|^2=O(s^{-2}).
    \end{align*}
    Therefore $h_\pm$ define Lipschitz functions on $M$ and 
    \begin{align*}
        h_+,h_-\in W^{1,2}(M ,e^{-f}dV_g).
    \end{align*}
    This implies that $w\in W^{1,2}(M,e^{-f}dV_g)$. By \eqref{eq:poincare}, we get that
    \begin{align*}
        \int_M |\na w|^2e^{-f}dV_g>\lambda\int_M w^2e^{-f}dV_g.
    \end{align*}
    Since $w$ is a radial function, $|\na w|^2=(w^{\pr}(s))^2$. Hence,
    \begin{align}\label{eq:w-poincare}
        \int_0^T (w^{\pr}(s))^2 \mu(s)ds>\lambda\int_0^T w(s)^2\mu(s)ds.
    \end{align}
    On the other hand, by the differential equation \eqref{eq:h-divegence form}, multiplying $h_{\pm}$ and integration by parts we can get
    \begin{align}\label{eq:hpm eq}
        \int_0^T \big( (h_{\pm}^\pr(s))^2+|L_s|^2h_{\pm}(s)^2 \big)\mu(s)ds=\lambda \int_0^T h_{\pm}(s)^2\mu(s) ds.
    \end{align}
    Hence, by the definition of $w$ and
    \begin{align*}
        \int_0^T (w^\pr(s))^2 \mu(s)ds=&\int_0^T \big((h_+^\pr(s))^2+c^2(h_-^\pr(s))^2\big) \mu(s)ds\\
        \leq &\lambda\int_0 ^T (h_+(s)^2+c^2h_-(s)^2)\mu(s)ds\\
        =&\lambda \int_0^T w(s)^2\mu(s)ds,
    \end{align*}
    which contradicts \eqref{eq:w-poincare}. This contradiction yields that if $h\not\equiv0$, then $h\geq 0$ on $(0,T)$ or $h\leq 0$ on $(0,T)$. To see that $h$ has a strict sign on $(0,T)$, if $h$ attains $0$ at some $s_0\in (0,T)$, then $s_0$ must be a critical point, i.e., $h^{\pr}(s_0)=0$. However, uniqueness of the regular equation \eqref{eq:critical-fprime} then forces $h\equiv 0$.
\end{proof}

We also need the following standard regular-singular uniqueness theorem in the next section.

\begin{lem}\label{lem:regular-singular}
    Suppose a smooth function $y$ defined on an interval $I$ containing $0$, with $y(0)=0$, satisfies
    \begin{align}\label{eq:regular-singular-y}
        y^{\pr\pr}+\left( \frac{1}{s}+O(s) \right) y^\pr-\left( \frac{1}{s^2}+O(1) \right) y=0
    \end{align}
    near $s=0$.  If $y^{\pr}(0)=0$, then $y(s)=0$ for sufficiently small $|s|$.
\end{lem}

\begin{proof}
    Since $y(0)=0$, there exists a smooth function $v$ defined on $I$ such that
    \begin{align*}
        y=sv.
    \end{align*}
    Since $y$ satisfies \eqref{eq:regular-singular-y}, we can compute that $v$ satisfies
    \begin{align}\label{eq:second-order-v}
        v^{\pr\pr}+\left( \frac{3}{s}+p(s) \right)v^\pr+q(s)v=0,
    \end{align}
    with $p(s)=O(s)$ and $q$ bounded near $s=0$. Since $y(0)=y^{\pr}(0)=0$, let $s\to 0$ in \eqref{eq:regular-singular-y} we can get that
    \begin{align*}
        y^{\pr\pr}(0)+y^{\pr\pr}(0)-\frac{1}{2}y^{\pr\pr}(0)=0,
    \end{align*}
    which implies that $y^{\pr\pr}(0)=0$. Hence,
    \begin{align}\label{eq:initial-v}
        &v(0)=y^{\pr}(0)=0,\\
        &v^{\pr}(0)=y^{\pr\pr}(0)=0.
    \end{align}
    From equation \eqref{eq:second-order-v} we can get
    \begin{align}\label{eq:v-eq-integfacotr}
        \big(v^{\pr}s^3e^{\int_0^s p(r)dr}\big)^{\pr}+q(s)e^{\int_0^s p(r) dr}s^3 v=0.
    \end{align}
    Integrating \eqref{eq:v-eq-integfacotr} while using \eqref{eq:initial-v} gives us
    \begin{align}\label{eq:ineq-v-firstorder}
        |v^{\pr}(s)|\leq C s \sup_{[0,s]}|v|,
    \end{align}
    for any $ |s|\leq s_0$, where $s_0$ is a sufficiently small number and $C$ is a constant independent of $s$. Integrating \eqref{eq:ineq-v-firstorder} and using \eqref{eq:initial-v}, we can get that
    \begin{align*}
        \sup_{[0,s]}|v|\leq Cs^2\sup_{[0,s]}|v|
    \end{align*}
    for any $|s|\leq s_0$. This forces that $v=0$ for sufficiently small $|s|$. From this we can get that $y=0$ for sufficiently small $|s|$.
\end{proof}

\section{ proof of theorem \ref{thm:main-s4}}
In this section, we will give a complete classification of cohomogeneity one shrinking gradient Ricci solitons on $\Sph^4$ and hence prove Theorem \ref{thm:main-s4}. For cohomogeneity one actions on $\Sph^4$, by Proposition \ref{prop:action-s4}, there are three cases need to be considered as listed in Table \ref{tab-cohomogeneity-s4}.

\begin{table}[htbp]
    \centering
    \small
    \renewcommand{\arraystretch}{1.15}
    \begin{tabular}{l l l l l l}
        \toprule
        \textit{Case}&\textit{M} & \textit{Acting group} & \textit{Action} & \textit{Principal orbit} & \textit{Singular orbits} \\
        \midrule
        I & \(\Sph^4\) & \(\mathrm{SO}(2) \times \mathrm{SO}(3)\) & Sum action & \(\Sph^1 \times \Sph^2\) & \((\Sph^1, \Sph^2)\) \\
        
       II& \(\Sph^4\) & \(\mathrm{SU}(2)\) & Suspension & \(\Sph^3\) & \((\{\mathrm{pt}\}, \{\mathrm{pt}\})\) \\

       III & \(\Sph^4\) & \(\mathrm{SO}(3)\) & Conjugation & \(\mathrm{SO}(3)/D_2\) & \((\mathbb{RP}^2, \mathbb{RP}^2)\) \\
        \bottomrule
    \end{tabular}
    \caption{cohomogeneity one actions on $\Sph^4$} 
    \label{tab-cohomogeneity-s4}    
\end{table}
We will apply the results in Section~3 and consider each case separately. For $\operatorname{SO}(2)\times \operatorname{SO}(3)$ and $\operatorname{SO}(3)$ actions, the idea is to find an  appropriate quantity $P$ such that we can apply Lemma \ref{lem:comparison zero} to conclude that the potential function is constant. For $\operatorname{SU}(2)$ action, we will see below, is relatively easy to handle. Indeed, we can get rotational symmetry in this case by an application of the maximum principle.

Throughout this section, we assume that $(\Sph^4,g,f)$ is a cohomogeneity one shrinking gradient Ricci soliton with $g$ of the form \eqref{eq:cohom-one-metric} and $f=f(s)$ on the regular part. We write $h=f'$ as in \eqref{eq:def-h}.  As before, smoothness conditions \eqref{eq:invariant-function-endpoints} imply that
\begin{align}\label{eq:endpoitns-h}
    h(0)=h(T)=0
\end{align}
and $h$ can be extend to an odd function around $0,T$. By Proposition \ref{prop:eq-h}, $h$ satisfies $\mathscr L h=0$.

\subsection{The sum action of \texorpdfstring{$\operatorname{SO}(2)\times\operatorname{SO}(3)$}{}}
\label{subsec:sum-action-proof}

This is the case considered by Buttsworth~\cite{Buttsworth2022}. Suppose $(\Sph^4,g,f)$ is an $\operatorname{SO}(2)\times\operatorname{SO}(3)$-invariant cohomogeneity one shrinking gradient Ricci soliton. As shown in Table~\ref{tab-cohomogeneity-s4}, the principal orbit is $\Sph^2\times \Sph^1$ and two singular orbits are one copy of $\Sph^1$ and one copy of $\Sph^2$. We use the orbit
parameter such that the $\mathbb S^2$-orbit collapses at $s=0$ and the
$\mathbb S^1$-orbit collapses at $s=T$. By \cite[Section 2.1]{Buttsworth2022}, every invariant metric and potential
have the form
\begin{equation}\label{eq:sum-metric-section-four}
    g=ds^2+a(s)^2d\theta^2+b(s)^2g_{\mathbb S^2},
    \quad f=f(s),\qquad 0<s<T.
\end{equation}
where $a,b:(0,T)\to \mathbb R$ are positive smooth functions, $d\theta$ is the standard one form on $\Sph^1$, and $g_{\mathbb S^2}$ has constant sectional curvature 1.  The smooth
closing conditions imply~(cf.~\cite[Section 2.1]{Buttsworth2022}):
\begin{equation}\label{eq:sum-boundary-s4}
\begin{aligned}
    &b(0)=0,\quad b'(0)=1,\quad a(0)>0,\quad a'(0)=0,\\
    &a(T)=0,\quad a'(T)=-1,\quad b(T)>0,\quad b'(T)=0,\\
    &f^{\pr}(0)=f^{\pr}(T)=0.
\end{aligned}
\end{equation}
The shrinking soliton equation \eqref{eq:intro-soliton} with respect to the metric \eqref{eq:sum-metric-section-four} reads~(cf.~\cite[Section 2.1]{Buttsworth2022})
\begin{equation}\label{eq:soliton ODEs product action}
    \begin{aligned}
    -\frac{a^{\pr\pr}}{a}-2\frac{b^{\pr\pr}}{b}+f^{\pr\pr}=&\lambda,\\
    -\frac{a^{\pr\pr}}{a}-2\frac{a^\pr b^\pr}{ab}+f^{\pr}\frac{a^\pr}{a}=&\lambda,\\
    -\frac{b^{\pr\pr}}{b}-\frac{a^\pr b^\pr}{ab}+\frac{1-(b^\pr)^2}{b^2}+f^{\pr}\frac{b^\pr}{b}=&\lambda.
\end{aligned}
\end{equation}
With respect to the metric \eqref{eq:sum-metric-section-four}, the function $\mu$ defined by \eqref{eq:def-Vmu} has the form
\begin{align}\label{eq:mu form product}
    \mu=C_0ab^2e^{-f},
\end{align}
where $C_0$ is a positive constant independent of $s$. Let 
\begin{align}\label{eq:def-K}
    K=-\frac{a^{\pr\pr}}{a}.
\end{align}
Buttsworth proved the positivity of $K$.

\begin{lem}[{\cite[Proposition~1]{Buttsworth2022}}]\label{lem:positive K}
Let $(\Sph^4,g,f)$ be an $\operatorname{SO}(2)\times \operatorname{SO}(3)$-invariant cohomogeneity one shrinking gradient Ricci soliton with $(g,f)$ of the form \eqref{eq:sum-metric-section-four}. Let $K$ be defined as in \eqref{eq:def-K}. Then $K>0$ and $a^{\pr}<0$ on the whole regular interval $s\in (0,T)$.
\end{lem}

\begin{proof}
    Note that although the conclusion of \cite[Proposition~1]{Buttsworth2022} says that $K$ is nonnegative, we can derive that $K>0$ on $(0,T)$ by its proof. For the reader's convenience, we sketch the proof here.
    
    First, using the soliton equations \eqref{eq:soliton ODEs product action}, we can compute
    \begin{align}\label{eq:neagtive-aprime}
        (b^2e^{-f}a^{\pr})^{\pr}=-\lambda ab^2 e^{-f}<0.
    \end{align}
    Since $(b^2e^{-f}a^\pr)(0)=0$ by the boundary conditions \eqref{eq:sum-boundary-s4}, integrating \eqref{eq:neagtive-aprime} yields 
    \begin{align*}
        a^{\pr}(s)<0,\qquad 0<s<T.
    \end{align*}
    Next, for the positivity of $K$. By the soliton equations \eqref{eq:soliton ODEs product action}, we can compute
    \begin{align}\label{eq:K-first}
        K^{\pr}= \Big( h-2\frac{b^\pr}{b}\Big)K-2\frac{a^\pr}{a} \Big (\frac{b^\pr}{b} \Big)^2.
    \end{align}
    Combining this with $a^\pr<0$, we obtain
    \begin{align}\label{eq:K-first-integral}
        (b^2e^{-f}K)^{\pr}=-2b^2e^{-f} \frac{a^\pr}{a} \Big( \frac{b^\pr}{b}\Big)^2\geq 0.
    \end{align}
    Letting $s\to 0^{+}$ in the second equation of \eqref{eq:sum-boundary-s4} while using the boundary conditions \eqref{eq:sum-boundary-s4} at $s=0$ gives us
    \begin{align*}
        -\frac{a^{\pr\pr}}{a}(0)-2\frac{a^{\pr\pr}}{a}(0)=\la.
    \end{align*}
    Hence, $K(0)=\la/3>0$. And
    \begin{align*}
        K(s)>0\qquad \text{on}~(0,\varepsilon)
    \end{align*}
    for sufficiently small $\varepsilon>0$. Integrating \eqref{eq:K-first-integral} we can get
    \begin{align*}
        (b^2e^{-f}K)(s)\geq (b^2 e^{-f}K)(\varepsilon)>0\qquad \text{on}~(\var,T),
    \end{align*}
    which implies that $K>0$ throughout $(0,T)$.
\end{proof}

Now we can construct a barrier and use Lemma \ref{lem:comparison zero} to get $h\equiv0$ in this case $\Sph^4$ case.

\begin{prop}\label{prop:h=0 sum}
    Let $(\Sph^4,g,f)$ be an $\operatorname{SO}(2)\times \operatorname{SO}(3)$-invariant cohomogenenity one shrinking gradient Ricci soliton with $(g,f)$ of the form \eqref{eq:sum-metric-section-four}. Then the potential function $f$ is constant.
\end{prop}

\begin{proof}
    Let $\mu,K$ be defined as in \eqref{eq:def-Vmu}, \eqref{eq:def-K}. Then $\mu$ has the form \eqref{eq:mu form product} and  by Lemma \ref{lem:positive K},
    \begin{align*}
        K>0,\quad a^{\pr}<0\qquad\mathrm{on}~(0,T).
    \end{align*}
    Let 
    \begin{align*}
        P=-aa^{\pr}.
    \end{align*}
    Then $P>0$ on $(0,T)$. We can use ODEs \eqref{eq:soliton ODEs product action} to compute that
    \begin{align*}
        \mathscr LP=-4KP,
    \end{align*}
    where $\mathscr L$ is the operator defined in \eqref{eq:operator-L}.  By the boundary conditions \eqref{eq:sum-boundary-s4} and soliton equations \eqref{eq:soliton ODEs product action}, we can see as $s\to 0^+$
    \begin{align*}
        P(s)=C_1s+O(s^2),\qquad \mu(s)=C_2 s^2+O(s^3)
    \end{align*}
    and, with $r=T-s\to 0^+$,
    \begin{align*}
        P(T-r)=C_1^{\pr}r+O(r^2),\qquad \mu(T-r)=C_2^{\pr}r+O(r^2).
    \end{align*}
    Here $C_1,C_2$ and $C_1^\pr, C_2^\pr$ are positive constants independent of $s,r$. By the boundary conditions \eqref{eq:sum-boundary-s4} of $h$, we can get that $z=h/P$ extends smoothly on $[0,T]$. Moreover,
    \begin{align*}
        (\mu P^2)(T)=(\mu P^2)(0)=0.
    \end{align*}
    Using Lemma \ref{lem:comparison zero} with $\Theta=-4K$ we get that $h\equiv 0$ and hence the proposition is proved.
\end{proof}

\subsection{The suspension action of \texorpdfstring{$\operatorname{SU}(2)$}{}}
\label{subsec:suspension-action-proof}

If $(\Sph^4,g,f)$ is an $\operatorname{SU}(2)$-invariant cohomogeneity one shrinking gradient Ricci soliton, then the principal orbit is $\operatorname{SU}(2)$ and two singular orbits are both fixed points. By \cite[Theorem~3.1]{Donovan2025}, we can choose a basis $X_1,X_2,X_3$ of $\mathfrak{su}(2)$ with
\begin{align}\label{eq:milnor frame}
    [X_1,X_2]=2X_3,\qquad [X_2,X_3]=2X_1,\qquad [X_3.X_1]=2X_2,
\end{align}
such that the $\operatorname{SU}(2)$-invariant soliton metric $g$ and potential $f$ has the form
\begin{equation}\label{eq:su2-bianchi-metric}
    g=ds^2+a_1(s)^2\omega_1^2+a_2(s)^2\omega_2^2+a_3(s)^2\omega_3^2,\quad f=f(s),\quad 0<s<T,
\end{equation}
where $\omega_i$ is the dual coframe of $X_i$ for each $i\in\lbrace 1,2,3 \rbrace$ and $a_i:(0,T)\to \mathbb R$ is a positive smooth function for each $1\leq i\leq 3$.  Let 
\begin{align}
    \ell_i&=\frac{a_i^\pr}{a_i},\quad  \forall\, i\in \{ 1,2,3 \},\label{eq:def-li}\\
    \xi &= \ell_1+\ell_2+\ell_3-f^{\pr}.\label{eq:def-xi}
\end{align}
Then the soliton equations \eqref{eq:tangential-soliton-eq} with respect to the metric \eqref{eq:su2-bianchi-metric} are~(cf.~\cite{Buttsworth2025})
\begin{equation}\label{eq:li system}
    \begin{aligned}
        \xi^\pr=& -\ell_1^2-\ell_2^2-\ell_3^2-\lambda,\\
        \ell_i^{\pr}=&-\xi\ell_i+r_i-\lambda,
    \end{aligned}
\end{equation}
where
\begin{align}\label{eq:def-ri}
    r_i=2\frac{a_i^4-(a_j^2-a_k^2)^2}{a_1^2 a_2^2 a_3^2},\qquad \lbrace i,j,k \rbrace=\lbrace 1,2,3 \rbrace .
\end{align}
Note that the different normalization \eqref{eq:milnor frame} used here compared with \cite{Buttsworth2025}. 
Smoothness extension of the metric $g$ to the two singular orbits~(cf.~\cite{VerdianiZiller2022}) imply that
\begin{align}\label{eq:smoothness Su2}
    \frac{a_i}{a_j}\longrightarrow 1,\qquad\mathrm{as}~ s\downarrow 0~ \mathrm{and}~s\uparrow T.
\end{align}
With the system \eqref{eq:li system} and initial conditions \eqref{eq:smoothness Su2}, we can get rotational symmetry in this case by applying the maximum principle instead of using Lemma \ref{lem:comparison zero}.

\begin{prop}\label{prop:su2 rotation}
    Let $(\mathbb S^4,g,f)$ be an $\operatorname{SU}(2)$-invariant cohomogeneity one shrinking gradient Ricci soliton with $(g,f)$ of the form \eqref{eq:su2-bianchi-metric}. Then it is rotationally symmetric.
\end{prop}

\begin{proof}
    Let $\ell_i$ be defined as in \eqref{eq:def-li}. Then $\ell_i$ satisfy  ODEs \eqref{eq:li system}. To prove that $(M,g)$ is rotationally symmetric, it suffices to show that $a_1=a_2=a_3$.
    
    Suppose that $a_1,a_2,a_3$ are not identical. Let
    \begin{align*}
        m_0=\max_{s\in [0,T]}\left\lbrace \frac{a_i(s)}{a_j(s)}: 1\leq i,j\leq 3,\,i\neq j\right\rbrace.
    \end{align*}
    By our hypothesis and boundary conditions \eqref{eq:smoothness Su2}, there exist $1\leq i,j\leq 3,\,i\neq j$ and $s_0\in (0,T)$ such that
    \begin{align*}
        m_0=\frac{a_i}{a_j}(s_0)>1.
    \end{align*}
    Then at $s_0$,
    \begin{align*}
        a_i(s_0)>a_j(s_0),\qquad a_i(s_0)\geq a_k(s_0).
    \end{align*}
    We define
    \begin{align*}
        q=\log \frac{a_i}{a_j}.
    \end{align*}
    Then 
    \begin{align*}
        q^\pr=\frac{a_i^\pr}{a_i}-\frac{a_j^\pr}{a_j}=\ell_i-\ell_j.
    \end{align*}
    Using the equations \eqref{eq:li system}, we can compute that at $s=s_0$,
    \begin{align*}
        q^{\pr\pr}+\xi q^{\pr}=r_i-r_j=4\frac{(a_i^2-a_j^2)(a_i^2+a_j^2-a_k^2)}{a_1^2a_2^2a_3^2}>0.
    \end{align*}
    However, since $s_0$ is a maximum point of $q$, we must have $q^\pr(s_0)=0$ and $q^{\pr\pr}(s_0)\leq 0$, which is a contradiction. Hence
    \begin{align*}
        a_1=a_2=a_3
    \end{align*}
    and $(M,g)$ is rotationally symmetric.
\end{proof}

\subsection{The irreducible conjugation action of \texorpdfstring{$\operatorname{SO}(3)$}{}}
\label{subsec:irreducible-action-proof}

If $(\Sph^4,g,f)$ is an $\operatorname{SO}(3)$-invariant cohomogeneity one shrinking gradient Ricci soliton with an $\operatorname{SO}(3)$-invariant potential $f$,  then the principal orbit is
$\operatorname{SO}(3)/(\mathbb Z_2\times\mathbb Z_2)$ and the two singular
orbits are copies of $\mathbb{RP}^2$. On the principal part, after passing to a double cover, $(g,f)$ has the form \eqref{eq:su2-bianchi-metric} as in the $\operatorname{SU}(2)$-invariant case. The difference is the boundary expansions. In this case, after relabelling the coefficients, $a_1$ collapses at the left endpoint and $a_2$ collapses at the right endpoint. By \cite{VerdianiZiller2022}~(or \cite[Proposition~3.1]{BK2023}), smoothness at the first $\mathbb{RP}^2$ orbit means that, with the normalization \eqref{eq:milnor frame}, $a_1$ extends to an odd function and as $s\to 0^+$,
\begin{align}\label{eq:SO3 smooth initial}
    a_1(s)=4s+O(s^3),\quad a_2(-s)=a_3(s),\quad a_2(0)>0.
\end{align}
while at the second singular orbit the same expansion holds after replacing
$s$ by $T-s$ and interchanging the collapsing coefficient $a_1$ with $a_2$. More precisely, as $s\to 0^+$,
\begin{align}\label{eq:SO3 smooth terminal}
    \hat{a}_2(s)=4r+O(s^3),\quad \hat{a}_1(-s)=\hat{a}_3(s),\quad \hat{a}_1(0)>0,
\end{align}
where $\hat{a}_i(s)=a_i(T-s)$, $i\in\{1,2,3\}$. As in the $\operatorname{SU}(2)$-invariant case, we define $\xi,\ell_i$ as in \eqref{eq:def-li} and \eqref{eq:def-xi}. For our use, for any $1\leq i\leq 3$ we define
\begin{align}\label{eq:def-Ri}
    R_i=\frac{a_i}{a_j a_k},\qquad \lbrace i,j,k \rbrace=\lbrace 1,2,3 \rbrace.
\end{align}
Since the metric $g$ on the principal part is the same as in the $\operatorname{SU}(2)$-invariant case, by \cite{Buttsworth2025}, the shrinking soliton equation \eqref{eq:intro-soliton} in this $\operatorname{SO}(3)$-invariant case reduces to the following system:

\begin{align}
    -\frac{a_1^{\pr\pr}}{a_1}-\frac{a_2^{\pr\pr}}{a_2}-\frac{a_3^{\pr\pr}}{a_3}+f^{\pr\pr}&=\lambda,\label{eq:radial-so3}\\
    -\frac{a_1^{\pr\pr}}{a_1}+\frac{a_1^\pr}{a_1}\Big( f^{\pr}-\frac{a_2^\pr}{a_2}-\frac{a_3^\pr}{a_3} \Big) +r_1 &=\lambda,\label{eq:a1-so3}\\
     -\frac{a_2^{\pr\pr}}{a_2}+\frac{a_2^\pr}{a_2}\Big( f^{\pr}-\frac{a_1^\pr}{a_1}-\frac{a_3^\pr}{a_3} \Big) +r_2 &=\lambda,\label{eq:a2-so3}\\
      -\frac{a_3^{\pr\pr}}{a_3}+\frac{a_3^\pr}{a_3}\Big( f^{\pr}-\frac{a_1^\pr}{a_1}-\frac{a_2^\pr}{a_2} \Big) +r_3 &=\lambda,\label{eq:a3-so3}
\end{align}
where $r_i$ is defined in \eqref{eq:def-ri}. If we use the variables $\xi,\,\ell_i,\, R_i$, then the soliton equations \eqref{eq:radial-so3}--\eqref{eq:a3-so3} reduce to the following first-order ODEs:
\begin{align}
    \xi^{\pr}&=-\ell_1^2-\ell_2^2-\ell_3^2-\lambda,\label{eq:xi}\\
    \ell_i^\pr&=-\xi\ell_i+r_i-\lambda,\label{eq:li}\\
    R_i^{\pr}&=(\ell_i-\ell_j-\ell_k)R_i,\label{eq:Ri}
\end{align}
 Recall the function $\mu$ is defined in \eqref{eq:def-Vmu}. With respect to the $\operatorname{SO}(3)$-invariant metric \eqref{eq:su2-bianchi-metric}, it has the form:
\begin{align}\label{eq:mu form so3}
    \mu(s)=C_0a_1 a_2 a_3 e^{-f},
\end{align}
where $C_0$ is a positive constant independent of $s$.

The rough idea of the classification in this case is to find a function $P$ satisfying conditions in Lemma \ref{lem:comparison zero} such that we can conclude the soliton potential $f$ is constant. Comparing with the above two cases, this is relatively more difficult and follows from several lemmas. The first lemma gives us the order of the warping functions.

\begin{lem}\label{lem:order cab}
    Let $(\Sph^4,g,f)$ be an $\operatorname{SO}(3)$-invariant cohomogeneity one shrinking gradient Ricci soliton with $(g,f)$ of the form \eqref{eq:su2-bianchi-metric}. Then on $(0,T)$, it holds that
    \begin{align}\label{eq:order ai}
        a_3>a_1,\qquad a_3>a_2
    \end{align}
    and
    \begin{align}
        U:=\ell_1-\ell_3>0,\qquad V:=\ell_2-\ell_3<0.
    \end{align}
\end{lem}

\begin{proof}
    By the boundary conditions \eqref{eq:SO3 smooth initial} and \eqref{eq:SO3 smooth terminal}, we have that
    \begin{align*}
        \frac{a_1}{a_3}(0)=0,\quad \frac{a_1}{a_3}(T)=1,\quad \frac{a_2}{a_3}(0)=1,\quad \frac{a_2}{a_3}(T)=0.
    \end{align*}
    Let
    \begin{align*}
        m_1:=\max_{s\in [0,T]} \frac{a_1(s)}{a_3(s)},\qquad m_2:=\max_{s\in [0,T]}\frac{a_2(s)}{a_3(s)}.
    \end{align*}
    Suppose $m_1\geq m_2$ and $m_1> 1$, then as the computations in the proof of Lemma \ref{prop:su2 rotation}, $q:=\log(a_1/a_3)$ satisfies
    \begin{align}\label{eq:q comparison}
        q^{\pr\pr}+\xi q^\pr=r_1-r_3=4\frac{(a_1^2-a_3^2)(a_1^2+a_3^2-a_2^2)}{a_1^2a_2^2a_3^2}.
    \end{align}
   Let $s_0\in (0,T)$ be the point such that
   \begin{align*}
    \frac{a_1}{a_3}(s_0)=m_1.    
   \end{align*}
   Since $m_1\geq m_2$ and $m_1>1$, $a_1(s_0)\geq a_2(s_0)$ and $a_1(s_0)>a_3(s_0)$. Hence,
   \begin{align*}
       (q^{\pr\pr}+\xi q^\pr)(s_0)>0.
   \end{align*}
   However, since $s_0$ is the maximum point of $q$ in the interior of $[0,T]$, we must have
   \begin{align*}
       q^{\pr}(s_0)=0,\qquad q^{\pr\pr}(s_0)\leq 0,
   \end{align*}
   which is a contradiction. Hence it can not happen $m_1\geq m_2$ and $m_1>1$. By the same argument, we can show that it can not happen $m_2\geq m_1$ and $m_2>1$. Hence $m_1,m_2\leq 1$. This shows that
   \begin{align*}
       a_1\leq a_3,\qquad a_2\leq a_3.
   \end{align*}
   If $a_1(s_1)=a_3(s_1)$ for some $s_1\in (0,T)$, then $q$ attains its maximum 0 at $s_1$. At $s_1$, we can use \eqref{eq:q comparison} to get
   \begin{align*}
        q^{\pr}(s_1)=0,\qquad q^{\pr\pr}(s_1)=0.
   \end{align*}
   Now since $s_1\in (0,T)$ corresponds to the regular part, the ODE \eqref{eq:q comparison} around $s_1$ is a regular ODE, which means that all coefficients in this equation are smooth. Hence by the uniqueness result of regular ODE, $q(s)\equiv 0$ on $(0,T)$. This contradicts to the boundary condition \eqref{eq:SO3 smooth initial} that $\lim_{s\to 0^+}q(s)=-\infty$. Hence $a_1<a_3$ on $(0,T)$. By the same method, we can show that $a_2<a_3$ on $(0,T)$.

   For the signs of $U,V$. We compute the signs of their first derivatives. For this, by the definition of $R_i$ in \eqref{eq:def-Ri} while using \eqref{eq:order ai}, we can see that
   \begin{align*}
       R_3>R_1,\quad R _3>R_2\qquad\mathrm{on}~(0,T).
   \end{align*}
    This implies that
   \begin{align*}
       r_1-r_3=4(R_1-R_3)(R_1+R_3-R_2)<0,\\
       r_2-r_3=4(R_2-R_3)(R_2+R_3-R_1)<0.
   \end{align*}
   Since $\mu$ has the form \eqref{eq:mu form so3},
   \begin{align}\label{eq:mu-prime}
       \frac{\mu^\pr}{\mu}=\frac{a_1^\pr}{a_1}+\frac{a_2^\pr}{a_2}+\frac{a_3^\pr}{a_3}-f^{\pr}=\xi.
   \end{align}
   Combining this with the equations \eqref{eq:li}, we can compute
   \begin{align}
       (\mu U)^{\pr}=\mu(r_1-r_3)<0,\label{eq:muU diff sign}\\
       (\mu V)^{\pr}=\mu(r_2-r_3)<0. \label{eq:muV diff sign}
   \end{align}
    By the boundary conditions \eqref{eq:SO3 smooth terminal} we know that $U(T)$ is bounded and $\mu(T)=0$, hence integrating \eqref{eq:muU diff sign} backward from $T$ gives $U>0$. For $V$, it is bounded at $0$ and $\mu(0)=0$. Integrating \eqref{eq:muV diff sign} forward from $0$ gives $V<0$.
\end{proof}

For an $\operatorname{SO}(3)$-invariant cohomogeneity one shrinking gradient Ricci soliton $(\Sph^4,g,f)$. By Lemma \ref{lem:u-change sign}, either $h\equiv 0$, or $h$ does not change its sign on $(0,T)$. If $h\equiv 0$, then the shrinking soliton reduces to an Einstein metric. Hence, it suffices to consider the case that $h$ does not change its sign on $(0,T)$. After reversing the interval and relabeling the collapsing directions if necessary, we may assume
\begin{align}\label{eq:negative h}
    h<0\qquad \text{on}~(0,T).
\end{align}
 The next lemma gives a more precise description of boundary conditions of $a_i$ and $h$.

\begin{lem}\label{lem:precise expansion}
    Let $(\Sph^4,g,f)$ be an $\operatorname{SO}(3)$-invariant cohomogeneity one shrinking gradient Ricci soliton with $(g,f)$ of the form \eqref{eq:su2-bianchi-metric}. Suppose $h=f^{\pr}$ satisfies \eqref{eq:negative h}. Then there are positive numbers $d_{\pm},\tau_{\pm}$ such that
    \begin{align}
        a_2(s)&=d_--\tau_-s+O(s^2),\quad a_3(s)=d_-+\tau_- s+O(s^2),\quad s\to 0, \label{eq:expansion-a2-a3}\\
        a_1(T-r)&= d_+-\tau_+ r+O(r^2),\quad a_3(T-r)=d_++\tau_+r+O(r^2)\quad r\to 0.\label{eq:expansion-a1-a3}
    \end{align}
    Moreover,
    \begin{align}\label{eq:def-beta}
        \beta:=h^{\pr}(0)=f^{\pr\pr}(0)<0.
    \end{align}
\end{lem}

\begin{proof}
    By the boundary condition \eqref{eq:SO3 smooth initial} and Lemma \ref{lem:order cab}, we know there are constants $d_->0$ and $\tau_-\geq 0$ such that \eqref{eq:expansion-a2-a3} holds. It suffices to exclude the possibility $\tau_-=0$. For a contradiction, we assume that $\tau_-=0$. Let
    \begin{align*}
        q=\log\left( \frac{a_2}{a_3} \right).
    \end{align*}
    Since $\tau_-=0$, $a_2(0)=a_3(0)$ and $a_2^{\pr}(0)=a_3^{\pr}(0)$, which implies that
    \begin{align*}
        q(0)=q^{\pr}(0)=0.
    \end{align*}
    Moreover, as the computations in the proof of Proposition \ref{prop:su2 rotation}, $q$ satisfies
    \begin{align*}
        q^{\pr\pr}+\xi q^{\pr}=4\frac{(a_2^2-a_3^2)(a_2^2+a_3^2-a_1^2)}{a_1^2a_2^2a_3^2}.
    \end{align*}
    This can be written in the form
    \begin{align*}
        q^{\pr\pr}+\xi q^{\pr} -F(s) q=0,
    \end{align*}
    where
    \begin{align*}
        F(s)=\frac{8(a_2^2+a_3^2-a_1^2)}{a_1^2a_2a_3}\frac{\sinh q}{q},
    \end{align*}
    with $\sinh q/q$ interpreted as $1$ at $q=0$. The boundary condition \eqref{eq:SO3 smooth initial} and $\tau_-=0$ implies
    \begin{align}\label{eq:xi-F near zero}
        \xi=\frac{1}{s}+O(s),\qquad F(s)=\frac{1}{s^2}+O(1).
    \end{align}
    By Lemma \ref{lem:regular-singular}, $q(s)\equiv 0$ for sufficiently small $s>0$, contradicting $a_2<a_3$ on $(0,T)$. Therefore, $\tau_->0$. By the same method, we can show that $\tau_+>0$.

    It remains to show $\beta=h^{\pr}(0)<0$. By our hypothesis \eqref{eq:negative h} and boundary condition $h(0)=0$ in \eqref{eq:endpoitns-h}, $\beta\leq 0$. Suppose $\beta=0$. By Proposition \ref{prop:eq-h}, $h$ is a smooth function defined on $[0,T]$ satisfying
    \begin{align}\label{eq:h eq xi-form}
        h^{\pr\pr}+\xi h^{\pr}+(\lambda-|L_s|^2)h=0
    \end{align}
    with
    \begin{align}\label{eq:h-hprime-zero}
        h(0)=h^{\pr}(0)=0,
    \end{align}
    where we have used $\xi=\ell_1+\ell_2+\ell_3-f^{\pr}=\operatorname{tr}L_s-h$. By the definition of $|L_s|^2$ in \eqref{eq:def-H-Ls}, with respect to the $\operatorname{SO}(3)$-invariant metric,
    \begin{align}\label{eq:Ls near zero}
        |L_s|^2=\ell_1^2+\ell_2^2+\ell_3^2=\frac{1}{s^2}+O(1),\qquad \text{as}~s\to 0^+.
    \end{align}
    By \eqref{eq:xi-F near zero} and \eqref{eq:Ls near zero}, equation \eqref{eq:h eq xi-form} satisfied by $h$ also has the form \eqref{eq:regular-singular-y} with the initial conditions \eqref{eq:h-hprime-zero}. Hence, by Lemma \ref{lem:regular-singular}, $h(s)\equiv 0$ for sufficiently small $s>0$, contradicting to our hypothesis \eqref{eq:negative h} that $h<0$ on $(0,T)$. This contradiction shows that $\beta=h^{\pr}(0)<0$.
\end{proof}

Next lemma provides us a candidate function $P$ needed for applying Lemma \ref{lem:comparison zero}. 

\begin{lem}\label{lem:candidate-P}
    Under the hypothesis of Lemma \ref{lem:precise expansion}, let
    \begin{align}\label{eq:def-P-so3}
        P=\frac{a_1a_2}{a_3}
    \end{align}
    and
    \begin{align}\label{eq:def-Ai}
        A_i=\ell_i+R_j+R_k-R_i.
    \end{align}
    Then 
    \begin{align}\label{eq:candidate-P}
        \mathscr L P=\Theta P,\qquad\Theta=r_1+r_2-r_3+2UV-2\ell_3^2,
    \end{align}
    where $\mathscr L$ is the operator defined in \eqref{eq:operator-L}. Moreover, for any $s_0\in (0,T)$, if $A_3(s_0)\leq 0$, then $\Theta(s_0)<0$.
\end{lem}

\begin{proof}
    Since $P^\pr/P=\ell_1+\ell_2-\ell_3$, substitution of the soliton equations \eqref{eq:li} into $\mathscr LP/P$ gives \eqref{eq:candidate-P}. 

    Next, we show the implication of $\Theta(s_0)<0$ from $A_3(s_0)\leq 0$. The following quantities are evaluated at $s_0$ and we omit $s_0$ for simplicity.  A direct computation yields
    \begin{align*}
        r_1+r_2-r_3=2(R_1+R_2-R_3)^2-8(R_3-R_1)(R_3-R_2).
    \end{align*}
    If $R_1+R_2-R_3\geq 0$, then $A_3 \leq 0$ implies $(R_1+R_2-R_3)^2\leq \ell_3^2$. Hence,
    \begin{align*}
        r_1+r_2-r_3=&2(R_1+R_2-R_3)^2-8(R_3-R_1)(R_3-R_2)\\
        \leq & 2\ell_3^2-8(R_3-R_1)(R_3-R_2).
    \end{align*}
    Consequently,
    \begin{align*}
        \Theta=& r_1+r_2-r_3+2UV-2\ell_3^2  \\
        \leq& -8(R_3-R_1)(R_3-R_2)+2UV\\
        <&0,
    \end{align*}
    where we have used Lemma \ref{lem:order cab} to conclude $R_3>R_1$, $R_3>R_2$ and $UV<0$ on $(0,T)$.

    \noindent If $R_1+R_2-R_3<0$, then
    \begin{align*}
        r_1+r_2-r_3=&2(R_1+R_2-R_3)^2-8\big(R_2-(R_1+R_2-R_3)\big)\big(R_1-(R_1+R_2-R_3)\big)\\
        <& -6(R_1+R_2-R_3)^2 \\
        <&0.
    \end{align*}
     Since $UV<0$ on $(0,T)$, equation \eqref{eq:candidate-P} again gives $\Theta<0$.
\end{proof}

By Lemma \ref{lem:comparison zero} and Lemma \ref{lem:candidate-P}, it suffices to prove $A_3\leq 0$. To solve this, we need to introduce two more quantities in this next lemma.

\begin{lem}\label{lem:introduce-XZ}
    Under the hypothesis of Lemma \ref{lem:candidate-P}, we define
    \begin{align}\label{eq:def-XZ}
        X=\frac{h}{2}-A_3,\qquad Z=A_3-A_2.
    \end{align}
    Then
    \begin{equation}\label{eq:system-XZ}
        \begin{aligned}
            X^{\pr}&=\left( \xi-2\ell_3 \right) X+X^2+EZ+\frac{h^2}{4},\\
            Z^\pr&=-(\xi+4R_2)Z+4DX,
        \end{aligned}
    \end{equation}
    where
    \begin{align*}
        E=U+2(R_3-R_1),\qquad D=R_3-R_2.
    \end{align*}
    Moreover, if $X(s_0)\geq 0$, $Z(s_0)\geq 0$ for some $s_0\in (0,T)$, then $X(s),Z(s)\geq 0$ for any $s\geq s_0$.
\end{lem}

\begin{proof}
    By the computations in Appendix~A~(see~\eqref{eq:Ai-appendix}, \eqref{eq:system-XZ-Appendix}),
    \begin{equation}\label{eq:Ai-first}
        \begin{aligned}
            A_i^\pr=&A_jA_k-A_i^2+(R_j+R_k-3R_i)A_i\\
        &+\frac{1}{2}(h^\pr-h(\ell_j+\ell_k-\ell_i)),\qquad \lbrace i,j,k \rbrace=\lbrace 1,2,3 \rbrace.
        \end{aligned}
    \end{equation}
    and $X,\,Z$ satisfy the system \eqref{eq:system-XZ}. For the forward invariance statement, suppose $X(s_0),Z(s_0)\geq 0$ for some $s_0\in (0,T)$. By Lemma \ref{lem:order cab} and our convention \eqref{eq:negative h},
    \begin{align*}
        E>0,\quad D>0, \quad h<0, \qquad\text{on}~(0,T).
    \end{align*}
    Then on $X=0,\,Z\geq 0$,
    \begin{align*}
        X^{\pr}=EZ+\frac{h^2}{4}>0,
    \end{align*}
    while on $Z=0,\, X\geq 0$,
    \begin{align*}
        Z^{\pr}=4DX\geq 0.
    \end{align*}
    This proves the forward invariance of $X,\,Z\geq 0$.
\end{proof}

Note that Lemma \ref{lem:introduce-XZ} only tells us that the quadrant $X,\,Z\geq 0$ is forward invariance, it does not say that we actually have $X,\,Z\geq 0$ on $(0,T)$. On the other hand, since we assume $h<0$ and $A_3=\frac{h}{2}-X$, $A_3\leq 0$ directly follows from  $X\geq 0$. Hence, it is important for us to analyze the sign of $X$. Next lemma shows that the the initial signs of $X,Z$ depend on three constants: $\lambda,\,\beta,\,d_-$.

\begin{lem}\label{lem:gamma-sign}
    Under the hypothesis of Lemma \ref{lem:introduce-XZ}, recall that $\lambda$ is the shrinking soliton constant in \eqref{eq:intro-soliton}, $\beta,\,d_-$ are constants defined in \eqref{eq:def-beta} and \eqref{eq:expansion-a2-a3}. Let
    \begin{align}
        \ga=(\lambda+\beta)d_-^2.
    \end{align}
    Then
    \begin{itemize}
        \item If $\ga\geq 12$, then $X,\,Z>0$ for sufficiently small $s>0$;
        \item  If $\ga<12$, then $X,\,Z<0$ for sufficiently small $s>0$.
    \end{itemize}
\end{lem}

\begin{proof}
    By the computations of Taylor expansions in the Appendix~A~(see~ \eqref{eq:Taylor-X-first-order}),
    \begin{align}\label{eq:precise expansion X}
        X=\frac{\ga -12}{2d_-^2}s+O(s^2).
    \end{align}
    To determine the sign of $Z$, by its equation in \eqref{eq:system-XZ}, for any $s_0,s\in (0,T)$ we have
    \begin{align}\label{eq:integral-Z}
        e^{\int_{s_0}^s(\xi(r)+4R_2(r))dr}Z(s)-Z(s_0)=4 \int_{s_0}^s D(\tau)X(\tau)e^{\int_{s_0}^\tau (\xi(r)+4R_2(r))dr} d\tau.
    \end{align}
    By the definition of $Z$ in \eqref{eq:def-XZ} and the boundary condition \eqref{eq:SO3 smooth initial}, $\lim_{\var\to 0^+}Z(\var)$ exists and hence $Z(0)$ is well defined. Moreover, the integrating factor satisfies
    \begin{align*}
        e^{\int_{s_0}^{s}(\xi(r)+4R_2(r))dr}=O(s^2).
    \end{align*}
    Let $s\to 0^+$ in \eqref{eq:integral-Z},
    \begin{align}\label{eq:Z-integral-X}
        Z(s_0)=4\int_{0}^{s_0} D(\tau)X(\tau)e^{\int_{s_0}^\tau (\xi(r)+4R_2(r))dr} d\tau.
    \end{align}
    This shows that $Z(s)$ has the same sign as $X(s)$ for sufficiently small $s$. Hence, by \eqref{eq:precise expansion X}, for sufficiently small $s>0$, $X,\,Z>0$ if $\ga>12$ and $X,\,Z<0$ if $\ga<12$. 

    It remains to handle $\ga=12$. By the computations in Appendix~A~(see~\eqref{eq:Taylor-X-third-order}),
    \begin{align*}
        X=\frac{\beta^2}{8}s^3+O(s^4)>0
    \end{align*}
    for sufficiently $s>0$. And \eqref{eq:Z-integral-X} gives $Z(s)>0$ for sufficiently small $s$ as well.
\end{proof}

By Lemma \ref{lem:introduce-XZ} and Lemma \ref{lem:gamma-sign}, if $\ga\geq 12$, then we can get $A_3\leq 0$. Hence, it suffices to consider the case $\ga< 12$. The next lemma shows that in this case, $X<0$ implies $Z<0$.

\begin{lem}\label{lem:both-negative-XZ}
    Under the hypothesis of Lemma \ref{lem:gamma-sign}, if $\ga<12$ and $X(s_0)<0$ for some $s_0\in (0,T)$, then $Z(s_0)<0$.
\end{lem}

\begin{proof}
    By Lemma \ref{lem:gamma-sign}, $\ga<12$ implies $X(s),\,Z(s)<0$ for sufficiently small $s$. If $Z(s_0)\geq 0$,  we define
    \begin{align*}
        \sigma=\inf \lbrace s\in (0,s_0]:Z(s)=0  \rbrace.   
    \end{align*}
    Then $0<\sigma\leq s_0$ and
    \begin{align*}
        Z^{\pr}(\sigma)\geq 0.
    \end{align*}
    The second equation of \eqref{eq:system-XZ} gives
    \begin{align}\label{eq:sign-Z-prime}
        0\leq Z^{\pr}(\sigma)=4D(\sigma)X(\sigma).
    \end{align}
    Since $D>0$ on $(0,T)$ by Lemma \ref{lem:order cab}, \eqref{eq:sign-Z-prime} implies that $X(\sigma)\geq 0$. By the forward invariance of the quadrant $X,\,Z\geq 0$ in Lemma \ref{lem:introduce-XZ}, we can get that $X(s_0)\geq 0$, which is a contradiction.
\end{proof}

Now we can show that $A_3\leq 0$ in both cases of $\ga$.

\begin{lem}\label{lem:A3-sign}
    Let $(\Sph^4,g,f)$ be an $\operatorname{SO}(3)$-invariant cohomogeneity one shrinking gradient Ricci soliton with $(g,f)$ of the form \eqref{eq:su2-bianchi-metric}. Suppose $h=f^{\pr}$ satisfies \eqref{eq:negative h}. Let $A_3$ be defined as in \eqref{eq:def-Ai}. Then we have $A_3\leq 0$ on $(0,T)$.
\end{lem}

\begin{proof}
    If $\ga \geq 12$, then Lemma \ref{lem:introduce-XZ} and Lemma \ref{lem:gamma-sign} imply $X\geq 0$ on $(0,T)$. Hence, by our hypothesis \eqref{eq:negative h},
    \begin{align*}
        A_3=-X+\frac{h}{2}<0,\qquad\text{on}~(0,T).
    \end{align*}
    Now suppose $\ga<12$. From the expansions \eqref{eq:SO3 smooth terminal} and \eqref{eq:expansion-a1-a3},
    \begin{align*}
        A_3(T-r)=-\frac{2\tau_+}{d_+}+O(r)<0
    \end{align*}
    for sufficiently small $r>0$. For a contradiction, we assume that $A_3$ is positive somewhere. Let
    \begin{align*}
        s_*=\sup\lbrace s\in (0,T):A_3(s)>0 \rbrace .
    \end{align*}
    Then
    \begin{align}\label{eq:A3-critical}
        A_3(s_*)=0,\qquad A_3^{\pr}(s_*)\leq 0,\qquad A_3\leq 0 ~\text{on}~[s_*,T).
    \end{align}
    At $s_*$,
    \begin{align*}
        X(s_*)=-A_3+\frac{h}{2}=\frac{h}{2}<0.
    \end{align*}
    Lemma \ref{lem:both-negative-XZ} therefore gives $Z(s_*)<0$.  By the definition of $A_i,\,E,\,Z$ and Lemma \ref{lem:order cab}, 
    \begin{align*}
        A_1-A_3=\ell_1 -\ell_3+2(R_3-R_1)= E>0,\qquad A_3-A_2=Z,
    \end{align*}
    we obtain
    \begin{align}\label{eq:sign-A1A2}
        A_1(s_*)=E(s_*)>0,\qquad A_2(s_*)=-Z(s_*)>0.
    \end{align}
    It remains to determine the sign of the potential term in \eqref{eq:Ai-first}.

    Let $P,\Theta$ be the functions defined in \eqref{eq:def-P-so3}, \eqref{eq:candidate-P}. Since $A_3\leq 0$ on $[s_*,T)$, Lemma \ref{lem:candidate-P} implies that $\Theta<0$ on $[s_*, T)$.  Let $\mu$ be defined as in \eqref{eq:mu form so3} and
    \begin{align*}
        W:=-\mu P^2\left( \frac{h}{P} \right)^{\pr}.
    \end{align*}
    By \eqref{eq:critical-fprime}, \eqref{eq:mu-prime} and \eqref{eq:candidate-P}, we can compute
    \begin{align}\label{eq:W-prime}
        W^{\pr}=\Theta \mu h P>0,\quad \text{on}~[s_*,T).
    \end{align}
    Near $T$, by \eqref{eq:SO3 smooth terminal},
    \begin{align*}
        \mu(T-r)=c_+r+O(r^2),\quad P(r)=4r+O(r^2),\quad r\to 0,
    \end{align*}
    where $c_+$ is a positive constant. Combining this with the boundary conditions \eqref{eq:endpoitns-h} of $h$, $h/P$ extends to s smooth function on $[s_*,T]$ and hence $(h/P)^{\pr}(T)$ is well defined. Therefore, 
    \begin{align*}
        \lim_{s\to T^{-}} W(s)=0.
    \end{align*}
    Integrating \eqref{eq:W-prime} gives
    \begin{align*}
        -\mu P^2\left( \frac{h}{P} \right)^{\pr}=W(s)<0,\qquad s_*\leq s<T
    \end{align*}
    and therefore
    \begin{align}\label{eq:sign-hP}
        \frac{h^\pr}{h}-\frac{P^\pr}{P}=\left( \frac{h}{P} \right)^{\pr}\Big/ \left( \frac{h}{P} \right) <0\quad \text{at}~s_*.
    \end{align}
    Since
    \begin{align*}
        \frac{P^\pr}{P}=\ell_1+\ell_2-\ell_3,
    \end{align*}
    evaluate the equation \eqref{eq:Ai-first} for $i=3$ at $s_*$ while using \eqref{eq:A3-critical}, \eqref{eq:sign-A1A2} and \eqref{eq:sign-hP} we can get
    \begin{align*}
        A_3^{\pr}(s_*) =& A_1A_2+\frac{1}{2}\left( h^{\pr}-h\frac{P^\pr}{P} \right)\\
        =& A_1A_2 +\frac{h}{2}\left ( \frac{h^\pr}{h} -\frac{P^\pr}{P} \right)>0.
    \end{align*}
    This contradicts to \eqref{eq:A3-critical}. Hence $A_3\leq 0$ everywhere.
\end{proof}
Now we can conclude that the potential function is also constant in the $\operatorname{SO}(3)$-invariant case.

\begin{cor}\label{cor:constant-f-so3}
    Let $(\Sph^4,g,f)$ be an $\operatorname{SO}(3)$-invariant cohomogeneity one shrinking gradient Ricci soliton with an $\operatorname{SO}(3)$-invariant potential function $f$. Then the potential function $f$ is constant.
\end{cor}

\begin{proof}
    By Lemma \ref{lem:precise expansion}, $P=a_1a_2/a_3$ and $\mu=C_0a_1a_2a_3e^{-f}$ satisfy the following expansions as $s,r\to 0^+$
    \begin{align*}
        P(s)=4s+O(s^2),\qquad P(T-r)=4r+O(r^2),\\
        \mu(s)=c_-s+O(s^2),\qquad \mu(T-r)=c_+ r+O(r^3),
    \end{align*}
    where $c_\pm$ are two positive constants. Since $h$ is smooth on $(0,T)$ and vanishes at both endpoints, $h/P$ extends smoothly to $[0,T]$. Also, as $s,r\to 0^+$
    \begin{align*}
        \mu P^2(s)=O(s^3),\qquad \mu P^2(T-r)=O(r^3).
    \end{align*}
    Now the corollary directly follows from Lemma \ref{lem:comparison zero}, \ref{lem:candidate-P}, \ref{lem:A3-sign}.
\end{proof}

Now we can prove our main theorem.

\begin{proof}[Proof of Theorem \ref{thm:main-s4}]
    By Lemma \ref{lem:invariant-potential}, we can choose a $G$-invariant potential function. Proposition \ref{prop:action-s4} allows the metric to be studied under one of the three reduced actions, i.e., $G$ is $\operatorname{SO}(2)\times\operatorname{SO}(3)$ or $\operatorname{SU}(2)$ or $\operatorname{SO}(3)$. By Proposition \ref{prop:h=0 sum} and Corollary \ref{cor:constant-f-so3}, if $G=\operatorname{SO}(2)\times \operatorname{SO}(3)$ or $\operatorname{SO}(3)$, then the shrinking soliton is Einstein. By the classification of four dimensional cohomogeneity one Einstein manifold in \cite{Broder2026}, we know it must be $\Sph^4$ with constant positive sectional curvature. By Proposition \ref{prop:su2 rotation}, if $G=\operatorname{SU}(2)$, then the shrinking soliton is rotationally symmetric. By the classification of rotationally symmetric shrinking solitons in \cite{Kotschwar2008}, it is also  $\Sph^4$ with constant positive sectional curvature.
\end{proof}

\section{Proof of Theorem \ref{thm:main-s2s2}}

In this section, we consider the classification of cohomogeneity one shrinking gradient Ricci solitons on $\Sph^2 \times \Sph^2$ and hence give a complete proof of Theorem \ref{thm:main-s2s2}.

By Proposition \ref{prop:action-s4} and Remark \ref{rem:different-configuration}, there are three cases need to be considered as listed in Table \ref{tab:S2xS2-configurations}.

\begin{table}[htbp]
    \centering
    \renewcommand{\arraystretch}{1.25}
    \resizebox{\textwidth}{!}{%
    \begin{tabular}{@{}llllll@{}}
        \toprule
        \textit{Case}
        & $M$
        & \textit{Acting group}
        & \textit{Action / configuration}
        & \textit{Principal orbit}
        & \textit{Singular orbits} \\
        \midrule
        I
        & $\Sph^2\times \Sph^2$
        & $\mathrm{SO}(2)\times\mathrm{SO}(3)$
        & Product action
        & $\Sph^1\times \Sph^2$
        & $(\Sph^2,\Sph^2)$ \\
        II
        & $\Sph^2\times \Sph^2$
        & $\mathrm{SO}(3)$
        & Same collapsing direction
        & $\mathrm{SO}(3)/C_m$, $m\geq1$
        & $(\Sph^2,\Sph^2)$ \\
        III
        & $\Sph^2\times \Sph^2$
        & $\mathrm{SO}(3)$
        & Different collapsing directions
        & $\mathrm{SO}(3)$
        & $(\Sph^2,\Sph^2)$ \\
        \bottomrule
    \end{tabular}%
    }
    \caption{The three cohomogeneity one configurations on $\Sph^2\times \Sph^2$.}
    \label{tab:S2xS2-configurations}
\end{table}
Here, the meaning of ``same collapsing direction" and ``different collapsing direction" will be clear in the subcases discussed below.
In the following, we will consider each case separately. As the classification in the $\Sph^4$ case, our main tool is the maximum principle and Lemma \ref{lem:comparison zero}.

Throughout this section, we assume that $(\Sph^2\times\Sph^2,g,f)$ is a cohomogeneity one shrinking gradient Ricci soliton with $g$ of the form \eqref{eq:cohom-one-metric} and $f=f(s)$ on the regular part. Let $h=f^{\pr}$ and we also have the boundary condition \eqref{eq:h-boundary} with the odd extension property of $h$ around $0,T$.

\subsection{The product action of \texorpdfstring{$\operatorname{SO}(2)\times \operatorname{SO}(3)$}{}} This case is similar to the sum action of $\operatorname{SO}(2)\times \operatorname{SO}(3)$ on $\Sph^4$, which is also considered by Buttsworth~\cite{Buttsworth2022}. In this case, the principal orbit is $\Sph^1\times \Sph^2$ and the two singular orbits are $\Sph^2$. The soliton equations on the principal part in this case are the same with the equations \eqref{eq:soliton ODEs product action} of the sum action of $\operatorname{SO}(2)\times\operatorname{SO}(3)$ on $\Sph^4$. But we have different boundary conditions~(cf.~\cite[Section~2.1]{Buttsworth2022}):
\begin{equation}\label{eq:product-boundary}
    \begin{aligned}
        &a(0)=0,\quad a^{\pr}(0)=1,\quad b(0)>0.\quad b^{\pr}(0)=0,\\
        &a(T)=0,\quad a^{\pr}(T)=-1,\quad b(T)>0,\quad b^{\pr}(T)=0,\\
        &f^{\pr}(0)=f^{\pr}(T)=0.
    \end{aligned}
\end{equation}

Unlike the sum action in $\Sph^4$ case, the method in the proof of Proposition \ref{prop:h=0 sum} fails since it is impossible that $a^\pr<0$ in view of the boundary conditions \eqref{eq:product-boundary}. Fortunately, in this case, the warping function $a$ is a desired comparison function.

\begin{prop}\label{prop:product-s2s2}
    Let $(\Sph^2\times \Sph^2,g,f)$ be an $\operatorname{SO}(2)\times \operatorname{SO}(3)$-invariant cohomogeneity one shrinking gradient Ricci soliton with $(g,f)$ of the form \eqref{eq:sum-metric-section-four}. Then the potential function $f$ is constant.
\end{prop}

\begin{proof}
    By the soliton equations \eqref{eq:soliton ODEs product action}, we can compute
    \begin{align*}
        \mathcal{L}a=-2\left( \frac{b^{\pr}}{b} \right)^2a.
    \end{align*}
    Let $z=h/a$. Then $z$ can be extended to a smooth function on $[0,T]$ by boundary conditions \eqref{eq:product-boundary}. Moreover, since $\mu$ has the form \eqref{eq:mu form product} in this case, boundary condition \eqref{eq:product-boundary} also implies that
    \begin{align*}
        \lim_{s\to 0^+}(\mu a^2)(s)=\lim_{s\to T^-}(\mu a^2)(s)=0.
    \end{align*}
    Then by Lemma \ref{lem:comparison zero}, we can get
    \begin{align}\label{eq:int-z-a}
        \int_0^T \Big((z^{\pr})^2 +2\big( \frac{b^\pr}{b} \big)^2z^2 \Big) \mu a^2 ds=0.
    \end{align}
    This implies that $z$ is a constant. If $z\neq 0$, then \eqref{eq:int-z-a} gives us that $b^\pr\equiv 0$ on $[0,T]$. If so, the second equation of \eqref{eq:soliton ODEs product action} descends to
    \begin{align*}
        a^{\pr\pr}=zaa^\pr-\lambda a.
    \end{align*}
    Multiplying by $2a^\pr$ and integrating by parts yields
    \begin{align*}
        \left[ (a^\pr)^2+\lambda a^2 \right]_0^T=2z\int_0^T a(a^{\pr})^2ds.
    \end{align*}
    By the boundary conditions \eqref{eq:product-boundary}, the left hand side is zero, while the integral is strictly positive. Hence $z=0$, which implies that $h\equiv0$.
\end{proof}

\subsection{\texorpdfstring{$\operatorname{SO}(3)$}{} action with the same collapsing direction}
Let $(\Sph^2\times \Sph^2,g,f)$ be an $\operatorname{SO}(3)$-invariant shrinking gradient Ricci soliton. Then the principal orbit is $\operatorname{SO}(3)/\mathbb Z_{m}$. The two singular orbits are both $\Sph^2$. As in the $\Sph^4$ case, after passing to a finite cover, $(g,f)$ on the principal part has the form \eqref{eq:su2-bianchi-metric} and the soliton equations on the principal part are the same with \eqref{eq:radial-so3}--\eqref{eq:Ri}.

Since the two singular orbits have codimension 2, there is a collapsing direction at both endpoints. In this case, we assume that the collapsing directions at both endpoints are the same and wlog, suppose $a_1$ collapses at both ends. This gives us the following boundary conditions~(cf.~\cite{VerdianiZiller2022}):
\begin{align}
    &a_1(0)=a_1(T)=0,\qquad a_2(0)=a_3(0)>0,\label{eq:boundary-so3-same-left}\\
    &a_2(T)=a_3(T)>0,\qquad a_1^{\pr}(0)=-a_1^{\pr}(T)=2m.\label{eq:boundary-so3-same-right}
\end{align}
First, we show that $a_2\equiv a_3$ in this case.

\begin{lem}\label{lem:biaxial}
    Let $(\Sph^2\times\Sph^2,g,f)$ be an $\operatorname{SO}(3)$-invariant shrinking gradient Ricci soliton with $(g,f)$ of the form \eqref{eq:su2-bianchi-metric} and the boundary conditions \eqref{eq:boundary-so3-same-left}--\eqref{eq:boundary-so3-same-right}. Then $a_2\equiv a_3$.
\end{lem}

\begin{proof}
    Let
    \begin{align*}
        M_0:=\max_{t\in [0,T]}\left\lbrace \frac{a_1(t)}{a_2(t)},\frac{a_1(t)}{a_3(t)},\frac{a_2(t)}{a_3(t)},\frac{a_3(t)}{a_2(t)} \right\rbrace.
    \end{align*}
    By the boundary conditions \eqref{eq:boundary-so3-same-left}--\eqref{eq:boundary-so3-same-right}, $M_0$ is well defined. If $M_0>1$, then one of the four ratios in the definition of $M_0$ must attain $M_0$ at some point in $(0,T)$. For example, we assume there exists $s_0\in (0,T)$ such that
    \begin{align*}
        \frac{a_1(s_0)}{a_2(s_0)}=M_0>1.
    \end{align*}
    Since the soliton equations are the same with \eqref{eq:li system},  as the computation in the proof of \eqref{eq:radial-so3}--\eqref{eq:a3-so3}, we can get
    \begin{align*}
        \left( \log\frac{a_1}{a_2} \right)^{\pr\pr}+\xi\left( \log\frac{a_1}{a_2} \right)^\pr=4\frac{(a_1^2-a_2^2)(a_1^2+a_2^2-a_3^2)}{a_1^2a_2^2a_3^2},
    \end{align*}
    where $\xi$ is defined as in \eqref{eq:def-xi}. Since $s_0$ is the maximum point of $a_1/a_2$ and $M_0>1$,
    \begin{align*}
        0\geq \left( \log\frac{a_1}{a_2} \right)^{\pr\pr}+\xi\left( \log\frac{a_1}{a_2} \right)^\pr=4\frac{(a_1^2-a_2^2)(a_1^2+a_2^2-a_3^2)}{a_1^2a_2^2a_3^2}>0,
    \end{align*}
    which is a contradiction. The other cases can be tackled similarly. Hence, $M_0\leq 1$, which implies that $a_2\equiv a_3$.
\end{proof}

\begin{cor}\label{cor:so3-same-boundary}
    Let $(\Sph^2\times \Sph^2,g,f)$ be an $\operatorname{SO}(3)$-invariant cohomogeneity one shrinking gradient Ricci soliton with $(g,f)$ of the form \eqref{eq:su2-bianchi-metric} and the boundary conditions \eqref{eq:boundary-so3-same-left}--\eqref{eq:boundary-so3-same-right}. Then $a_2=a_3$. If $h=f^{\pr}$ and we define
    \begin{align*}
        a:=a_1,\qquad b:=a_2=a_3,
    \end{align*}
    then the soliton equations are equivalent to the following system of $a,b,h$.
    \begin{equation}\label{eq:biaxial-system}
        \begin{aligned}
            a^{\pr\pr}&=\frac{2a^3}{b^4}-\frac{2a^\pr b^\pr}{b}+ha^\pr-\lambda a,\\
            b^{\pr\pr}&=\frac{4}{b}-\frac{2 a^2}{b^3}-\frac{a^\pr b^\pr}{a}-\frac{(b^\pr)^2}{b}+hb^\pr-\lambda b,\\
            h^\pr&=\lambda+\frac{a^{\pr\pr}}{a}+2\frac{b^{\pr\pr}}{b}
        \end{aligned}
    \end{equation}
\end{cor}

\begin{proof}
    By Lemma \ref{lem:biaxial}, $a_2\equiv a_3$. The soliton equations \eqref{eq:biaxial-system} are directly follows from \eqref{eq:radial-so3}--\eqref{eq:a3-so3} by letting $a_1=a$ and $a_2=a_3=b$.
\end{proof}

Next, we introduce a quantity $x$, whose sign would give us a contradiction if the soliton potential function is not constant.

\begin{lem}\label{lem:x-expansion}
    Let $a,b,h$ be functions defined in Corollary \ref{cor:so3-same-boundary}. Let $x$ be a smooth function on $[0,T]$ defined by
    \begin{align}\label{def-quantity-x}
        x:=a^\pr+\left( \frac{a}{b} \right)^2-2.
    \end{align}
    If $h^{\pr}(0)=\beta$, then near $s=0$,
    \begin{align}\label{eq:expansion-x-first}
        x=2m-2+\left( m\beta+\frac{2m(2m-2)}{b(0)^2} \right)s^2+O(s^4).
    \end{align}
\end{lem}

\begin{proof}
    By the parities of $a,b$ and boundary condition \eqref{eq:boundary-so3-same-left}, as $s\to 0$ we have
    \begin{equation}\label{eq:ab-expansion}
        \begin{aligned}
            &a(s)=2m s+\al s^3+O(s^5),\quad b(s)=b(0)+cs^2+O(s^4),\\
         &h(s)=\beta s+O(s^3),
        \end{aligned}
    \end{equation}
    where $\al,c$ are constants to be determined below. Indeed, substituting these expansions into the soliton equations \eqref{eq:biaxial-system} we can get
    \begin{align}\label{eq:alc-compute}
        \al=\frac{m\beta}{3}-\frac{4m}{3b(0)^2},\qquad c=\frac{1}{b(0)}-\frac{\la b(0)}{4}.
    \end{align}
    Combining \eqref{eq:ab-expansion}, \eqref{eq:alc-compute} with the definition \eqref{def-quantity-x} of $x$, we get the the expansion \eqref{eq:expansion-x-first} of $x$.
\end{proof}

Now we can prove the soliton potential is constant in this case.

\begin{prop}\label{prop:so3-product-same}
    Let $(\Sph^2\times \Sph^2,g,f)$ be an $\operatorname{SO}(3)$-invariant cohomogeneity one shrinking gradient Ricci soliton with $(g,f)$ of the form \eqref{eq:su2-bianchi-metric} and boundary conditions \eqref{eq:boundary-so3-same-left}--\eqref{eq:boundary-so3-same-right}. Then the soliton potential $f$ is constant.
\end{prop}

\begin{proof}
    Let $h=f^\pr$. Suppose $h$ is not identically zero, then by Lemma\ref{lem:u-change sign}, after orienting the interval appropriately, $h>0$ on $(0,T)$. By Lemma \ref{lem:regular-singular} and our assumption that $h$ doesn't vanish, this implies that 
    \begin{align*}
        \beta=h^\pr(0)> 0.
    \end{align*}
    By the expansions of $x$ near $s=0$ in Lemma \ref{lem:x-expansion},
    \begin{align}\label{eq:x-xprime-near-zero}
        x(s),x^\pr(s)>0\qquad\text{for sufficiently small}~s>0.
    \end{align}
    Using the ODEs \eqref{eq:biaxial-system}, whenever $0<s<T$ and $x(s)>0$ we have
    \begin{align*}
        (b^2e^{-f}a^{-1}x^{\pr})^{\pr}=b^2e^{-f}a^{-1}\left(x^{\pr\pr} +\Big(\frac{2b^\pr}{b}-\frac{a^\pr}{a}-h\Big)x^{\pr} \right)> 0.
    \end{align*}
    Combining this with \eqref{eq:x-xprime-near-zero}, we can get $x^\pr(s)>0$ for any $s\in (0,T)$. Hence, $x(s)>0$ on $(0,T)$. On the other hand, the boundary condition \eqref{eq:boundary-so3-same-right} yields
    \begin{align*}
        x(T)=a^{\pr}(T)-2=-2m-2<0,
    \end{align*}
    which is a contradiction. Therefore, the soliton potential $f$ must be a constant.
\end{proof}

\subsection{\texorpdfstring{$\operatorname{SO}(3)$}{} action with different collapsing directions}

Let $(\Sph^2\times \Sph^2,g,f)$ be an $\operatorname{SO}(3)$-invariant cohomogeneity one shrinking gradient Ricci soliton. By Remark \ref{rem:different-configuration}, different diagonal coefficients can collapse at the two endpoints only when $m=1$.
In this case, the principal orbit is $\operatorname{SO}(3)$ and both singular orbits
are copies of $\Sph^2$. On the principal part, $(g,f)$ has the form \eqref{eq:su2-bianchi-metric} and the soliton equations are \eqref{eq:radial-so3}--\eqref{eq:Ri}. As in Section~4, $h,\ell_i,\xi,R_i$ and $\mu$ are defines by \eqref{eq:def-li}, \eqref{eq:def-li}, \eqref{eq:def-Ri} and \eqref{eq:mu form so3}.

After relabeling, we may assume that $a_1$ collapses at $s=0$ and
$a_2$ collapses at $s=T$. Then the smooth-closing conditions are
\begin{equation}\label{eq:diff-left}
 a_1(s)=2s+O(s^3),\qquad
 a_2(s)=d_-+O(s^2),\qquad
 a_3(s)=d_-+O(s^2),
\end{equation}
and, with $r=T-s\to0^+$,
\begin{equation}\label{eq:diff-right}
 a_2(T-r)=2r+O(r^3),\qquad
 a_1(T-r)=d_++O(r^2),\qquad
 a_3(T-r)=d_++O(r^2),
\end{equation}
where $d_-,d_+>0$. At each endpoint, the collapsing coefficient is
smooth and odd while the noncollapsing coefficients and $f$ are
smooth and even of the endpoint distance. These are the $n=2$ smoothness conditions in \cite[equation~(9) and Table~4]{Donovan2025}.

Note that the boundary conditions \eqref{eq:diff-left}--\eqref{eq:diff-right} are similar with the case of irreducible conjugation $\operatorname{SO}(3)$ action on $\Sph^4$, which allows us to follow the comparison argument in Subsection~4.3. In the following, we will show that the ordering of the warping functions and the interior identities remain valid. The additional point is an endpoint expansion for $A_2$, which
replaces the terminal sign of $A_3$ used in the $\Sph^4$ case.

\begin{lem}\label{lem:diff-order}
Let $(\Sph^2\times \Sph^2,g,f)$ be an $\operatorname{SO}(3)$-invariant cohomogeneity one shrinking gradient Ricci soliton with $(g,f)$ of the form \eqref{eq:su2-bianchi-metric} and boundary conditions \eqref{eq:diff-left}--\eqref{eq:diff-right}. Then on $(0,T)$, we have
\begin{equation}\label{eq:diff-order}
 a_3>a_1,\qquad a_3>a_2,\qquad
 U:=\ell_1-\ell_3>0,\qquad V:=\ell_2-\ell_3<0.
\end{equation}
\end{lem}

\begin{proof}
By the boundary conditions \eqref{eq:diff-left}--\eqref{eq:diff-right}, the endpoint values of $a_1/a_3$ and $a_2/a_3$ are respectively $(0,1)$ and $(1,0)$. Then we can apply the maximum-principle argument in Lemma~\ref{lem:order cab} to the same equations \eqref{eq:li} to get $a_1,a_2<a_3$ on $(0,T)$. In particular, by the definition of $r_i$ in \eqref{eq:def-ri},
$r_1-r_3<0$ and $r_2-r_3<0$. Since $\mu$ has the form \eqref{eq:mu form so3}, $\mu'/\mu=\xi$. Using the soliton equations \eqref{eq:li}, we can compute
\begin{align}\label{eq:eq:sign-mu-UV}
    (\mu U)'=\mu(r_1-r_3)<0,\qquad
 (\mu V)'=\mu(r_2-r_3)<0.
\end{align}
By \eqref{eq:diff-left}--\eqref{eq:diff-right},
$\lim_{s\to T^-}\mu U=0$ and $\lim_{s\to0^+}\mu V=0$. Now $U>0$ and $V<0$ follows from integrating \eqref{eq:eq:sign-mu-UV} while using these boundary conditions.
\end{proof}

Suppose that $h$ is not identically zero. By Lemma~\ref{lem:u-change sign}, after
reversing the interval and interchanging $a_1,a_2$ if necessary,
we may assume
\begin{equation}\label{eq:diff-h-sign}
 h<0\quad\text{on }(0,T),\qquad \beta_+:=h'(T)>0.
\end{equation}
Indeed, the first inequality gives $h'(T)\geq0$ and Lemma \ref{lem:regular-singular} excludes the case $\beta_+=0$ under our assumption that $h$ doesn't vanish.

Let $A_i,X,Z$ be defined as in \eqref{eq:def-Ai} and \eqref{eq:def-XZ}. Since the computation in Lemma~\ref{lem:introduce-XZ} depends only on the soliton equations, in the present case we can also get
\begin{equation}\label{eq:diff-XZ}
 \begin{aligned}
 X'&=(\xi-2\ell_3)X+X^2+EZ+\frac{h^2}{4},\\
 Z'&=-(\xi+4R_2)Z+4DX,
 \end{aligned}
\end{equation}
where
\begin{align}\label{eq:def-E-D-s2s2}
     E=U+2(R_3-R_1)=A_1-A_3,\qquad D=R_3-R_2.
\end{align}
By Lemma \ref{lem:diff-order}, we know that
\begin{align}\label{eq:positive-E-D}
    E>0,\quad D>0\qquad \text{on}~(0,T).
\end{align}

\begin{lem}\label{lem:diff-signs}
Under the hypothesis of Lemma \ref{lem:diff-order} and \eqref{eq:diff-h-sign}, for every $s_0\in(0,T)$,
\begin{equation}\label{eq:diff-sign-implication}
 X(s_0)<0\quad\Longrightarrow\quad Z(s_0)<0.
\end{equation}
Moreover, as $r\to0^+$,
\begin{equation}\label{eq:diff-A2-endpoint}
 A_2(T-r)=-\frac{\beta_+}{2}r+O(r^3)
         =\frac{h(T-r)}2+O(r^3).
\end{equation}
Consequently, $A_3<0$ sufficiently close to $T$.
\end{lem}

\begin{proof}
Let $s_0\in (0,T)$ such that $X(s_0)<0$ and $(s_1,s_2)$ be the connected component of $\{X<0\}$ containing $s_0$. If $s_1>0$, then
$X(s_1)=0$ and $X'(s_1)\leq0$. By the first equation in \eqref{eq:diff-XZ}, we can get
\[
 E(s_1)Z(s_1)+\frac{h(s_1)^2}{4}\leq 0.
\]
Since $E>0$ by \eqref{eq:positive-E-D}, this implies that $Z(s_1)<0$. By multiplying an integrating factor and integrating \eqref{eq:diff-XZ}, we can see $Z(s_0)<0$ since $4DX<0$ on $(s_1,s_0]$.

Thus, for the proof of \eqref{eq:diff-sign-implication}, it suffices to consider the case $s_1=0$. Let $s_*\in(0,T)$ and
\[
 \Psi(s):=\exp\left(\int_{s_*}^{s}(\xi+4R_2)\,dt\right).
\]
By the boundary condition \eqref{eq:diff-left} near $0$, we can compute that as $s\to 0$,
\[
 \xi+4R_2=\frac3s+O(s),\qquad Z=O(s),\qquad
 \Psi(s)=c s^3(1+O(s^2)),\quad c>0.
\]
Thus $\lim_{s\to0^+}(\Psi Z)(s)=0$. Note that $\Psi(s)$ is the integrating factor of the second equation of \eqref{eq:diff-XZ}. Now we integrate it from $0$ to $s_0$ while using $s_1=0$ yields
\[
 \Psi(s_0)Z(s_0)=4\int_0^{s_0}\Psi(s) D(s)X(s)\,ds<0.
\]
This completes the proof of \eqref{eq:diff-sign-implication}.

For the endpoint expansion \eqref{eq:diff-A2-endpoint}, by \eqref{eq:diff-right} we can write
\[
 \begin{aligned}
 a_2(T-r)&=2r+\alpha r^3+O(r^5),\qquad
 a_1(T-r)=d_++p r^2+O(r^4),\\
 a_3(T-r)&=d_++q r^2+O(r^4),
 \end{aligned}
\]
where $\al,p,q$ are positive constants to be determined below. Adding the tangential equations \eqref{eq:a1-so3} and \eqref{eq:a3-so3} at the right
endpoint, and then using the normal equation \eqref{eq:radial-so3}, gives
\[
 p+q=\frac {2} {d_+}-\frac{\lambda d_+}{2},\qquad
 \beta_+=\lambda+3\alpha+\frac{2(p+q)}{d_+}
         =3\alpha+\frac{4}{d_+^2}.
\]
Since the derivatives defining $\ell_i$ are taken with respect to
$s$, direct substitution gives
\[
 A_2(T-r)=\left(-\frac{3\alpha}{2}-\frac2{d_+^2}\right)r+O(r^3)
         =-\frac{\beta_+}{2}r+O(r^3).
\]
In particular, this implies that $A_2<0$ near $T$. If $A_3\geq0$ at such a point, then $X=h/2-A_3<0$, whereas
$Z=A_3-A_2>0$, which contradicts \eqref{eq:diff-sign-implication}. Therefore, $A_3<0$ near $T$.
\end{proof}

\begin{prop}\label{prop:diff-constant}
Let $(\Sph^2\times \Sph^2,g,f)$ be an $\operatorname{SO}(3)$-invariant cohomogeneity one shrinking gradient Ricci soliton with $(g,f)$ of the form \eqref{eq:su2-bianchi-metric} and smooth-closing conditions \eqref{eq:diff-left}--\eqref{eq:diff-right}. Then the potential function $f$ is constant.
\end{prop}

\begin{proof}
Suppose otherwise and use the convention \eqref{eq:diff-h-sign}.
Let
\[
 P=\frac{a_1a_2}{a_3},\qquad
 \Theta=r_1+r_2-r_3+2UV-2\ell_3^2.
\]
Since the equations in the principal part are the same with \eqref{eq:xi}--\eqref{eq:Ri}, we can use the computation in Lemma \ref{lem:candidate-P} and the inequalities in Lemma~\ref{lem:diff-order} to get
\begin{equation}\label{eq:diff-comparison}
 \mathcal L P=\Theta P,\qquad
 A_3\leq0\ \Longrightarrow\ \Theta<0.
\end{equation}
Next, we prove that $A_3\leq0$ on $(0,T)$, following the last-zero argument in Lemma~\ref{lem:A3-sign}.

If $A_3$ is positive somewhere, then we define
\[
 s^*=\sup\{s\in(0,T):A_3(s)>0\}.
\]
By Lemma~\ref{lem:diff-signs}, $s^*\in (0,T)$. Moreover,
\begin{align}\label{eq:A3-critical-assumption}
     A_3(s^*)=0,\qquad A_3'(s^*)\leq0,\qquad
 A_3\leq0\quad\text{on }[s^*,T).
\end{align}
At $s^*$, we have $X(s^*)=h/2<0$, which implies that $Z(s^*)<0$ by Lemma~\ref{lem:diff-signs}. Consequently, by \eqref{eq:def-E-D-s2s2} and \eqref{eq:def-XZ},
\begin{equation}\label{eq:diff-A1A2}
 A_1(s^*)=E(s^*)>0,\qquad A_2(s^*)=-Z(s^*)>0.
\end{equation}
On $[s^*,T)$, we define
\[
 W=-\mu P^2\left(\frac hP\right)'.
\]
Since $\mathcal Lh=0$, \eqref{eq:diff-comparison} gives
\begin{align}\label{eq:W-derive-positive}
    W'=\Theta\mu hP>0.
\end{align}
The endpoint conditions \eqref{eq:diff-right} imply $P(T-r)=2r+O(r^3)$ and
$\mu(T-r)=c_+r+O(r^3)$, with $c_+>0$. Combining this with the boundary condition \eqref{eq:h-boundary} of $h$, we get that $h/P$ extends
smoothly across $T$,  hence $\lim_{s\to T^-}W(s)=0$. By this boundary value and the derivative \eqref{eq:W-derive-positive}, $W<0$ on $[s^*,T]$. By our sign assumption \eqref{eq:diff-h-sign} of $h$, $(h/P)(s^*)<0$. Hence,
\begin{equation}\label{eq:diff-log-derivative}
 \frac{h'}h-\frac{P'}P
 =\frac{(h/P)'}{h/P}=-\frac{W}{\mu P^2}\frac{1}{h/P}<0
 \quad\text{at }s^*.
\end{equation}
Since equations \eqref{eq:Ai-first} satisfied by $A_i$ are derived from soliton equations \eqref{eq:xi}--\eqref{eq:Ri}, they are also valid in the present case. Evaluating it for $i=3$ at $s^*$ while using
$P'/P=\ell_1+\ell_2-\ell_3$ and \eqref{eq:diff-A1A2}--\eqref{eq:diff-log-derivative}, we can get
\[
 A_3'(s^*)
 =A_1A_2+\frac12\left(h'-h\frac{P'}P\right)
 =A_1A_2+\frac h2\left(\frac{h'}h-\frac{P'}P\right)>0.
\]
This contradicts $A_3'(s^*)\leq0$ in \eqref{eq:A3-critical-assumption}. Thus $A_3\leq0$ on $(0,T)$, which implies $\Theta<0$ on $(0,T)$ by \eqref{eq:diff-comparison}.

Finally, at the two endpoints,
\[
 \begin{aligned}
 P(s)&=2s+O(s^3),& \mu(s)&=c_-s+O(s^3),\\
 P(T-r)&=2r+O(r^3),& \mu(T-r)&=c_+r+O(r^3),
 \end{aligned}
\]
where $c_-,c_+>0$. Therefore $h/P$ extends smoothly to $[0,T]$
and $\mu P^2$ vanishes at both endpoints. Then Lemma~\ref{lem:comparison zero} gives $h\equiv0$, contradicting \eqref{eq:diff-h-sign}. The proposition is proved.
\end{proof}

We can now complete the proof of Theorem~1.3.

\begin{proof}[Proof of Theorem~1.3]
By Proposition~\ref{prop:action-s4} and Remark~\ref{rem:different-configuration}, it suffices to consider the
three configurations in Table~\ref{tab:S2xS2-configurations}. By Lemma \ref{lem:invariant-potential}, we can assume that the potential function $f$ is also invariant under the group action. Then Propositions~\ref{prop:product-s2s2}, \ref{prop:so3-product-same} and \ref{prop:diff-constant} show that the potential function is constant in each case. Hence $g$ is Einstein. By~\cite[Theorem~1.1]{Broder2026}, $(\Sph^2\times \Sph^2,g)$ is isometric to the product of two round spheres of the same radius. This proves Theorem~\ref{thm:main-s2s2}.
\end{proof}

\appendix

\section{Taylor expansions of \texorpdfstring{$X$}{}}

\renewcommand{\theequation}{A.\arabic{equation}}
\setcounter{equation}{0}

In this appendix, we give a detailed computation of Taylor expansion of the quantity $X$ defined in Section~4.

Let $(\Sph^4,g,f)$ be an $\operatorname{SO}(3)$-invariant cohomogeneity one shrinking gradient Ricci soliton with $(g,f)$ of the form \eqref{eq:su2-bianchi-metric}. Then the warping functions $a_i$ and potential function $f$ satisfy the ODEs \eqref{eq:radial-so3}--\eqref{eq:a3-so3}. Moreover, by the boundary conditions \eqref{eq:SO3 smooth initial} and Lemma \ref{lem:precise expansion}, there are positive constants $d_-,\tau_-$ such that for sufficienly small $s$,
\begin{equation}\label{eq:expansion-first-a1a2a3}
    \begin{aligned}
        a_1(s)&=4s+O(s^3),\\
        a_2(s)&=d_--\tau_- s+O(s^2),\\
        a_3(s)&=d_-+\tau_- s+O(s^2).
    \end{aligned}
\end{equation}
To get higher order expansions, letting $s\to 0^+$ in \eqref{eq:a2-so3} and \eqref{eq:a3-so3} gives us
\begin{align*}
    a_2^{\pr\pr}(0)=a_3^{\pr\pr}(0)= \frac{\tau_-^2+2}{d_-}-\frac{\lambda d_-}{2}.
\end{align*}
Combining this with \eqref{eq:expansion-first-a1a2a3} and \eqref{eq:def-beta}, we can get
\begin{equation}
    \begin{aligned}
        a_1(s)  & = 4s+O(s^3),\\
        a_2(s) & = d_--\tau_- s+\frac{1}{2}\Big( \frac{\tau_-^2+2}{d_-}-\frac{\lambda d_-}{2} \Big)s^2+O(s^3),\\
        a_3(s) & = d_-+\tau_- s+\frac{1}{2}\Big( \frac{\tau_-^2+2}{d_-}-\frac{\lambda d_-}{2} \Big)s^2+O(s^3),\\
        h(s) & = \beta s+O(s^3).
    \end{aligned}
\end{equation}
Let
\[
\ell_i=\frac{a_i^\pr}{a_i},\quad \xi=\ell_1+\ell_2+\ell_3-h,\qquad \forall\,i\in \lbrace 1,2,3 \rbrace.
\]
Then we have
\begin{align}\label{eq:l1-expansion}
    \ell_1  =\frac{1}{s}+O(s),
\end{align}
and
\begin{equation}\label{eq:l2l3-expansion}
    \begin{aligned}
        \ell_2 & =-\frac{\tau_-}{d_-}+\Big( \frac{2}{d_-^2}-\frac{\lambda}{2} \Big) s+O(s^2),\\
        \ell_3 &=\frac{\tau_-}{d_-} +\Big( \frac{2}{d_-^2}-\frac{\lambda}{2} \Big) s+O(s^2).
    \end{aligned}
\end{equation}
Also,
\begin{align}
    \xi=\ell_1+\ell_2+\ell_3-h=\frac{1}{s}+O(s).
\end{align}
Let $R_i=a_i/(a_ja_k)$, where $\lbrace i,j,k \rbrace=\lbrace 1,2,3 \rbrace$. Then
\begin{align}
    R_1=\frac{a_1}{a_2a_3}=\frac{4}{d_-^2}s+O(s^3),
\end{align}
and
\begin{align}\label{eq:R2R3-expansion}
    R_2=\frac{a_2}{a_1a_3}=\frac{1}{4s}-\frac{\tau_-}{2d_-}+O(s),\qquad R_3=\frac{a_3}{a_1a_2}=\frac{1}{4s}+\frac{\tau_-}{2d_-}+O(s).
\end{align}
Let
\begin{align*}
    D:=R_3-R_2=\frac{a_3^2-a_2^2}{a_1a_2a_3}.
\end{align*}
By the above expansions of $a_1,a_2,a_3$,
\begin{align*}
    a_3^2-a_2^2=4d_-\tau_- s +O(s^3),\qquad a_1a_2a_3=4d_-^2s+O(s^3).
\end{align*}
This implies that $D(0)=\tau_-/d_-$. Moreover, by \eqref{eq:SO3 smooth initial}, $a_3^2-a_2^2$ and $a_1$ are smooth odd functions, while $a_2a_3$ is smooth even and nonzero at zero. Thus $D$ extends smoothly as an even function across $s=0$. Then we can get 
\begin{align}\label{eq:D-expansion}
    D(s)=\frac{\tau_-}{d_-}+O(s^2).
\end{align}
Let
\begin{align*}
    A_i:=\ell_i+R_j+R_k-R_i.
\end{align*}
Then equations \eqref{eq:l1-expansion}--\eqref{eq:D-expansion} give
\begin{align}\label{eq:Taylor-A2A3}
    A_2(s)= \Big( \frac{6}{d_-^2}-\frac{\lambda}{2} \Big) s+O(s^2),\qquad A_3(s)=\Big( \frac{6}{d_-^2}-\frac{\lambda}{2} \Big) s+O(s^2).
\end{align}
Finally, we define
\begin{align*}
    X=\frac{h}{2}-A_3,\qquad Z=A_3-A_2.
\end{align*}
The above expansions give
\begin{equation}\label{eq:Taylor-X-first-order}
    \begin{aligned}
         X(s)&=\frac{h(s)}{2}-A_3(s)\\
    & =\Big( \frac{\beta+\lambda}{2}-\frac{6}{d_-^2} \Big) s+O(s^2)\\
    &=\frac{\ga-12}{2d_-^2}s+O(s^2),
    \end{aligned}
\end{equation}
where $\ga:=(\la+\beta)d_-^2$. If $\ga=12$, then
\begin{align}\label{eq:XZ-second-order}
    X(s)=O(s^2),\qquad Z(s) =A_3(s)-A_2(s)=O(s^2).
\end{align}
In particular, this implies that both $X$ and $Z$ are smooth at zero. For deriving higher order expansions of $X, \,Z$ when $\ga=12$, we need to use equations satisfied by $X,\,Z$. For this, we first calculate the equations satisfied by $A_i$.

Since $-a_i^{\pr\pr}/a_i=-\ell_i^\pr-\ell_i^2$, by \eqref{eq:radial-so3} we can get
\begin{align*}
    -(\ell_1^\pr+\ell_2^\pr+\ell_3^\pr)-(\ell_1^2+\ell_2^2+\ell_3^2)+h^{\pr}=\lambda.
\end{align*}
Using equation \eqref{eq:li} satisfied by $\ell_i$, we obtain that
\begin{align*}
    \xi(\ell_1+\ell_2+\ell_3)-(r_1+r_2+r_3)+3\lambda-(\ell_1^2+\ell_2^2+\ell_3^2)+h^{\pr}=\lambda
\end{align*}
and hence
\begin{align*}
    \lambda =\frac{1}{2}\big(r_1+r_2+r_3+\ell_1^2+\ell_2^2+\ell_3^2-h^{\pr}-\xi(\ell_1+\ell_2+\ell_3)\big).
\end{align*}
Substitution it into the equation \eqref{eq:li} gives
\begin{align*}
    \ell_i^{\pr}=-\xi \ell_i+r_i-\frac{1}{2}\big(r_1+r_2+r_3+\ell_1^2+\ell_2^2+\ell_3^2\\
    -h^{\pr}-\xi(\ell_1+\ell_2+\ell_3)\big).
\end{align*}
Note that $\xi=\ell_1+\ell_2+\ell_3-h$, we have
\begin{align}\label{eq:li-another-form}
    \ell_i^{\pr}=\ell_j\ell_k-\ell_i^2+\frac{1}{2}(r_i-r_j-r_k)+\frac{1}{2} \big(h^\pr-h(\ell_j+\ell_k-\ell_i) \big).
\end{align}
Using \eqref{eq:Ri} we can compute
\begin{equation}\label{eq:RjRk-Ri}
    \begin{aligned}
        (R_j+R_k-R_i)^{\pr}=&-(R_i+R_j+R_k)\ell_i\\
    &+(R_i+R_j-R_k)\ell_j\\
    &+(R_i+R_k-R_j)\ell_k.    
    \end{aligned}
\end{equation}
Combining \eqref{eq:li-another-form} with \eqref{eq:RjRk-Ri} while using $r_i=2(R_i^2-(R_j-R_k)^2)$ we can get
\begin{align*}
    A_i^\pr=& \ell_i^\pr+(R_j+R_k-R_i)^{\pr}\\
    =& \ell_j\ell_k-\ell_i^2+\frac{1}{2} \big(h^\pr-h(\ell_j+\ell_k-\ell_i) \big)\\
     +&3R_i^2-R_j^2-R_k^2-2R_iR_j-2R_iR_k+2R_jR_k\\
    -&(R_i+R_j+R_k)\ell_i +(R_i+R_j-R_k)\ell_j+(R_i+R_k-R_j)\ell_k.
\end{align*}
Using $A_i=\ell_i+R_j+R_k-R_i$ we can write
\begin{equation}\label{eq:Ai-appendix}
    \begin{aligned}
         A_i^\pr=& A_jA_k-A_i^2+(R_j+R_k-3R_i)A_i\\
    &+\frac{1}{2}\big(h^{\pr}-h(\ell_j+\ell_k-\ell_i)\big)     
    \end{aligned}
\end{equation}
From the equations of $A_i$ and the definition of $X,\,Z$, by a direct computation, we can see that $X,\,Z$ satisfy the following ODEs
\begin{equation}\label{eq:system-XZ-Appendix}
    \begin{aligned}
        X^{\pr} &= (\xi-2\ell_3)X+X^2+EZ+\frac{h^2}{4},\\
    Z^{\pr} &= -(\xi+4R_2)Z+4DX.
    \end{aligned}
\end{equation}
The endpoint expansions above imply
\begin{align*}
    \xi-2\ell_3=\frac{1}{s}+O(1),\qquad \xi+4R_2=\frac{2}{s}+O(1).
\end{align*}
Also, from \eqref{eq:l1-expansion}, \eqref{eq:l2l3-expansion} and \eqref{eq:R2R3-expansion},
\begin{align*}
    E= &\ell_1-\ell_3+2(R_3-R_1)\\
     =& \frac{1}{s}-\frac{\tau_-}{d_-}+\frac{1}{2s}+\frac{\tau_-}{d_-}+O(s)\\
     =&\frac{3}{2s}+O(s).
\end{align*}
Finally,
\begin{align*}
    D=\frac{\tau_-}{d_-}+O(s^2),\qquad \frac{h^2}{4}=\frac{\beta^2}{4}s^2+O(s^4).
\end{align*}
Since $X,\,Z$ are smooth and satisfy \eqref{eq:XZ-second-order}, write their Taylor expansions as
\begin{align}\label{eq:Taylor-XZ}
    X(s)=x_2 s^2+x_3 s^3+O(s^4),\qquad Z(s)=z_2 s^2+z_3 s^3+O(s^4).
\end{align}
First consider
\begin{align*}
    Z^\pr=-(\xi+4R_2)Z+4DX.
\end{align*}
Comparing order $s$ term while using \eqref{eq:Taylor-XZ} gives us
\begin{align*}
    2z_2=-2z_2.
\end{align*}
Hence $z_2=0$. Next we use the first equation in \eqref{eq:system-XZ-Appendix}. At order $s$,
\begin{align*}
    2x_2s=x_2s+\frac{3}{2}z_2 s+O(s^2).
\end{align*}
The terms $X^2$ and $h^2/4$ have no common contribution at this order. Since $z_2=0$, this implies that $2x_2=x_2$ and hence $x_2=0$. Therefore,
\begin{align}\label{eq:XZ-cubic}
    X(s)=O(s^3),\qquad Z(s)=O(s^3).
\end{align}
Now we return to the $Z$-equation. Using \eqref{eq:XZ-cubic},
\begin{align*}
    4DX=O(s^3),
\end{align*}
whereas
\begin{align*}
    Z^\pr(s)=3z_3s^2+O(s^3).
\end{align*}
Combining this with the equation of $Z$ in \eqref{eq:system-XZ-Appendix} we can get
\begin{align*}
    -(\xi+4R_2)Z=-\Big( \frac{2}{s}+O(1) \Big)(z_3s^3+O(s^4))=-2z_3s^2+O(s^3).
\end{align*}
Comparing the coefficients of $s^2$,
\begin{align*}
    3z_3=-2z_3
\end{align*}
and therefore
\begin{align*}
    z_3=0,\qquad Z=O(s^4).
\end{align*}
Now we substitute 
\begin{align*}
    X=x_3s^3+O(s^4),\qquad Z=O(s^4)
\end{align*}
into the first equation of \eqref{eq:system-XZ-Appendix} and computing term by term:
\begin{align*}
    X^\pr&=3x_3s^2+O(s^3),\\
    (\xi-2\ell_3)X=\Big( \frac{1}{s}+O(1)& \Big)(x_3s^3+O(s^4))=x_3  s^2+O(s^3),\\
    X^2=O(s^6),&\qquad EZ=O(s^3),\\
    \frac{h^2}{4}=&\frac{\beta^2}{4} s^2+O(s^4).
\end{align*}
Consequently,
\begin{align*}
    3x_3 s^2+O(s^3)=\Big( x_3+\frac{\beta^2}{4} \Big) s^2+O(s^3).
\end{align*}
Thus
\begin{align*}
    3x_3=x_3+\frac{\beta^2}{4},
\end{align*}
which gives us $x_3=\beta^2/8$. Finally, we conclude that if $\ga=12$, then
\begin{align}\label{eq:Taylor-X-third-order}
    X(s)=\frac{\beta^2}{8} s^3+O(s^4).
\end{align}


\section*{References}


\vskip6mm
\small

\begin{enumerate}


\renewcommand{\labelenumi}{[\arabic{enumi}]}



\bibitem{Bamler} R. Bamler, \textit{Structure theory of non-collapsed limits of Ricci flows}, arXiv:2009.03243v2, 2021.

\bibitem{BCCD2024}
R. H. Bamler, C. Cifarelli, R. J. Conlon, and A. Deruelle,
\textit{A new complete two-dimensional shrinking gradient
K\"ahler-Ricci soliton},
Geom. Funct. Anal. \textbf{34} (2024), no.~2, 377--392.

\bibitem{BK2023}
R.~G. Bettiol and A.~M. Krishnan, 
\textit{Ricci flow does not preserve positive sectional curvature in dimension four}, Calculus of Variations and Partial Differential Equations \textbf{62} (2023), Article 13.

\bibitem{Bohm1998}
C.~B{\"o}hm,
\textit{Inhomogeneous {Einstein} metrics on low-dimensional spheres and other low-dimensional spaces},
Invent. Math. \textbf{134} (1998), no.~1, 145--176.



\bibitem{Broder2026}
K.~Broder,
\textit{Cohomogeneity-one Einstein metrics on closed $4$-manifolds},
arXiv:2605.24859 [math.DG], 2026.


\bibitem{Buttsworth2022}
T.~Buttsworth,
\textit{{$\mathrm{SO}(2)\times\mathrm{SO}(3)$}-invariant {Ricci} solitons and ancient flows on {$\mathbb{S}^4$}},
J. Lond. Math. Soc. (2) \textbf{106} (2022), no.~2, 1098--1130.

\bibitem{Buttsworth2025}
T.~Buttsworth,
\textit{$\operatorname{SU}(2)$-invariant steady gradient Ricci solitons
on four-manifolds},
Comm. Anal. Geom. \textbf{33} (2025), no.~2, 365--401.


\bibitem{Buzano2011}
M.~Buzano,
\textit{Initial value problem for cohomogeneity one gradient {Ricci} solitons},
J. Geom. Phys. \textbf{61} (2011), no.~6, 1033--1044.


\bibitem{Cao1996}
H.-D.~Cao,
\textit{Existence of gradient {K{\"a}hler--Ricci} solitons},
in \emph{Elliptic and Parabolic Methods in Geometry} (Minneapolis, MN, 1994), B.~Chow, R.~Gulliver, S.~Levy, and J.~Sullivan (eds.), A K Peters, Wellesley, MA, 1996, pp.~1--16.

\bibitem{CaoChenZhu2009}
H.-D.~Cao, B.-L.~Chen, and X.-P.~Zhu,
\textit{Recent developments on {Hamilton}'s {Ricci} flow},
in \emph{Geometric Flows}, Surveys in Differential Geometry, vol.~12, International Press, Somerville, MA, 2008, pp.~47--112.


\bibitem{CaoRibeiroZhou2021}
H.-D.~Cao, E.~Ribeiro Jr., and D.~Zhou,
\textit{Four-dimensional complete gradient shrinking {Ricci} solitons},
J. Reine Angew. Math. \textbf{778} (2021), 127--144.


\bibitem{CaoRibeiroTran2026}
X.~D.~Cao, E.~Ribeiro Jr., and H.~Tran, 
\textit{Rigidity of four-dimensional Kähler–Ricci solitons},
Communications in Analysis and Geometry. \textbf{34} (2026), no.~1, 89–114.


\bibitem{ChengZhou2017}
X.~Cheng and D.~Zhou,
\textit{Eigenvalues of the drifted Laplacian on complete metric
measure spaces},
Commun. Contemp. Math. \textbf{19} (2017), no.~1,
1650001, 17~pp.

\bibitem{CifarelliConlonDeruelle2024}
C. Cifarelli, R. J. Conlon, and A. Deruelle,
\textit{On finite time Type I singularities of the K\"ahler-Ricci
flow on compact K\"ahler surfaces},
J. Eur. Math. Soc. \textbf{28} (2026), no.~2, 463--504.


\bibitem{ConlonDeruelleSun2024}
R. J. Conlon, A. Deruelle, and S. Sun,
\textit{Classification results for expanding and shrinking gradient
K\"ahler-Ricci solitons},
Geom. Topol. \textbf{28} (2024), no.~1, 267--351.

\bibitem{DancerHallWang2013}
A.~S.~Dancer, S.~J.~Hall, and M.~Y.~Wang,
\textit{Cohomogeneity one shrinking {Ricci} solitons: An analytic and numerical study},
Asian J. Math. \textbf{17} (2013), no.~1, 33--62.


\bibitem{DancerWang2011}
A.~S.~Dancer and M.~Y.~Wang,
\textit{On {Ricci} solitons of cohomogeneity one},
Ann. Global Anal. Geom. \textbf{39} (2011), no.~3, 259--292.

\bibitem{Deng2026}
Y.~Deng, G.~Wang,
\textit{Classification of cohomogeneity one steady gradient Ricci solitons in dimensions four and five},
arXiv:2611.08206 (2026).

\bibitem{Donovan2025}
P.~Donovan,
\textit{Cohomogeneity one 4-dimensional gradient {Ricci} solitons},
J. Geom. Anal. \textbf{35} (2025), Art.~401, 39~pp.

\bibitem{DRT} N. Dung, E. Ribeiro Jr and H. Tran \textit{Conformally Kähler Ricci shrinkers with isoparametric potential},  arXiv:2612.13147 (2026).




\bibitem{EndersMuellerTopping2011}
J.~Enders, R.~M{\"u}ller, and P.~M.~Topping,
\textit{On {Type I} singularities in {Ricci} flow},
Comm. Anal. Geom. \textbf{19} (2011), no.~5, 905--922.

\bibitem{FeldmanIlmanenKnopf2003}
M. Feldman, T. Ilmanen, and D. Knopf,
\textit{Rotationally symmetric shrinking and expanding gradient
K\"ahler-Ricci solitons},
J. Differential Geom. \textbf{65} (2003), no.~2, 169--209.


\bibitem{Hamilton1982}
R.~S.~Hamilton,
\textit{Three-manifolds with positive {Ricci} curvature},
J. Differential Geom. \textbf{17} (1982), no.~2, 255--306.




\bibitem{Hoelscher2010}
C.~A.~Hoelscher,
\textit{Classification of cohomogeneity one manifolds in low dimensions},
Pacific J. Math. \textbf{246} (2010), no.~1, 129--185.


\bibitem{Koiso1990}
N.~Koiso,
\textit{On rotationally symmetric {Hamilton}'s equation for {K{\"a}hler--Einstein} metrics},
in \emph{Recent Topics in Differential and Analytic Geometry}, T.~Ochiai (ed.), Advanced Studies in Pure Mathematics, vol.~18-I, Academic Press, Boston, MA, 1990, pp.~327--337.


\bibitem{Kotschwar2008}
B.~Kotschwar,
\textit{On rotationally invariant shrinking {Ricci} solitons},
Pacific J. Math. \textbf{236} (2008), no.~1, 73--88.


\bibitem{LiNiWang2018}
X.~Li, L.~Ni, and K.~Wang,
\textit{Four-dimensional gradient shrinking solitons with positive isotropic curvature},
Int. Math. Res. Not. IMRN \textbf{2018} (2018), no.~3, 949--959.

\bibitem{LiWang2025}
Y. Li and B. Wang,
\textit{On K\"ahler Ricci shrinker surfaces},
Acta Math. \textbf{236} (2026), no.~1, 1--50.


\bibitem{Mostert}
P.~S.~Mostert,
\textit{On a compact Lie group acting on a manifold},
Annals of Mathematics \textbf{(2) 65} (1957), no. 3, 447–455.

\bibitem{MW} O. Munteanu and J.P. Wang \textit{Positively curved shrinking Ricci solitons are compact}, J. Differential Geom. \textbf{106} (2017), no. 3, 499–505.

\bibitem{MunteanuWang2019}
O. Munteanu and J. Wang,
\textit{Structure at infinity for shrinking Ricci solitons},
Ann. Sci. \'Ec. Norm. Sup\'er. \textbf{52} (2019),
no.~4, 891--925.

\bibitem{Naber2010}
A.~Naber,
\textit{Noncompact shrinking four solitons with nonnegative curvature},
J. Reine Angew. Math. \textbf{645} (2010), 125--153.


\bibitem{NiWallach2008}
L.~Ni and N.~Wallach,
\textit{On a classification of gradient shrinking solitons},
Math. Res. Lett. \textbf{15} (2008), no.~5, 941--955.


\bibitem{Page1978}
D.~N.~Page,
\textit{A compact rotating gravitational instanton},
Phys. Lett. B \textbf{79} (1978), no.~3, 235--238.


\bibitem{Parker1986}
J.~Parker,
\textit{4-dimensional {$G$}-manifolds with 3-dimensional orbits},
Pacific J. Math. \textbf{125} (1986), no.~1, 187--204.


\bibitem{Perelman2002}
G.~Perelman,
\textit{The entropy formula for the {Ricci} flow and its geometric applications},
arXiv:math/0211159 (2002).

\bibitem{Perelman2003}
G.~Perelman,
\textit{{Ricci} flow with surgery on three-manifolds},
arXiv:math/0303109 (2003).

\bibitem{Straume1996}
E.~Straume,
\textit{Compact connected {Lie} transformation groups on spheres with low cohomogeneity, {I}},
Mem. Amer. Math. Soc. \textbf{119} (1996), no.~569.

\bibitem{Tian1990}
G. Tian,
\textit{On Calabi's conjecture for complex surfaces with positive first Chern class},
Invent. Math. \textbf{101} (1990), no.~1, 101--172.

\bibitem{TianZhu2000}
G. Tian and X. Zhu,
\textit{Uniqueness of K\"ahler-Ricci solitons},
Acta Math. \textbf{184} (2000), no.~2, 271--305.

\bibitem{TianZhu2002}
G. Tian and X. Zhu,
\textit{A new holomorphic invariant and uniqueness of K\"ahler-Ricci solitons},
Comment. Math. Helv. \textbf{77} (2002), no.~2, 297--325.


\bibitem{VerdianiZiller2022}
L.~Verdiani and W.~Ziller,
\textit{Smoothness conditions in cohomogeneity one manifolds},
Transform. Groups \textbf{27} (2022), no.~1, 311--342.

\bibitem{WangZhu2004}
X.-J. Wang and X. Zhu,
\textit{K\"ahler-Ricci solitons on toric manifolds with positive first Chern class},
Adv. Math. \textbf{188} (2004), no.~1, 87--103.




\end{enumerate}
\end{document}